\documentclass[pdflatex,sn-mathphys-num]{sn-jnl}

\usepackage{graphicx}%
\usepackage{multirow}%
\usepackage{amssymb,amsbsy,amsmath,amsfonts,amssymb,amscd,amsthm}%
\usepackage{mathrsfs}%
\usepackage[title]{appendix}%
\usepackage{xcolor}%
\usepackage{textcomp}%
\usepackage{manyfoot}%
\usepackage{booktabs}%
\usepackage{algorithm}%
\usepackage{algorithmicx}%
\usepackage{algpseudocode}%
\usepackage{listings}%
\usepackage{latexsym}
\usepackage{amssymb,amsbsy,amsmath,amsfonts,amssymb,amscd,amsthm}
\usepackage{subfigure}
\usepackage{hyperref}
\usepackage{dsfont}
\usepackage{mathtools}
\usepackage{pdfsync}
\usepackage{epsfig,epstopdf}
\usepackage{caption}

\newcommand{\beq}{\begin{equation}}
\newcommand{\eeq}{\end{equation}}
\newcommand{\beqa}{\begin{eqnarray}}
\newcommand{\eeqa}{\end{eqnarray}}

\newcommand {\e}  {\varepsilon}

\numberwithin{equation}{section}
\numberwithin{prpstn}{section}
\numberwithin{ass}{section}
\numberwithin{rmrk}{section}

\theoremstyle{thmstyleone}%
\theoremstyle{thmstyletwo}%

\theoremstyle{thmstylethree}%

\begin{document}

\title[Article Title]{Phenotype-structured travelling waves in non-local PDE models of cell dispersal}


\author[1,4]{\fnm{Sara} \sur{Bernardi}}\email{sara.bernardi@polito.it}

\author[2]{\fnm{Valeria} \sur{Giunta}}\email{valeria.giunta@swansea.ac.uk}

\author[1]{\fnm{Tommaso} \sur{Lorenzi}}\email{tommaso.lorenzi@polito.it}

\author[3]{\fnm{Kevin J.} \sur{Painter}}\email{kevin.painter@polito.it}

\affil[1]{\orgdiv{Department of Mathematical Sciences ``G. L. Lagrange''}, \orgname{Politecnico di Torino}, \orgaddress{\street{Corso Duca degli Abruzzi 24}, \postcode{10129} \city{Torino}, \country{Italy}}}

\affil[2]{\orgdiv{Department of Mathematics}, \orgname{Swansea University}, \orgaddress{\street{Computational Foundry, Bay Campus}, \city{Swansea}, \postcode{SA1 8EN}, \country{UK}}}

\affil[3]{\orgdiv{DIST}, \orgname{Politecnico di Torino}, \orgaddress{\street{Viale Pier Andrea Mattioli, 39}, \postcode{10125} \city{Torino}, \country{Italy}}}

\affil[4]{\orgdiv{Institute of Atmospheric Sciences and Climate}, \orgname{National Research Council of Italy}, \orgaddress{\street{Corso Fiume 4}, \postcode{10133} \city{Torino}, \country{Italy}}}

\abstract{As our understanding of the processes underpinning biological movement has developed, mathematical models for these processes have advanced accordingly. One example has been the extension of classical local PDE models into non-local formulations. However, while these can account for additional complexity, their properties and dynamics remain poorly understood compared to their local counterparts. Here we combine two popular forms of non-local models: non-local advection-diffusion models, which can incorporate the outcomes of non-local interactions, and phenotype-structured models, which allow within-population heterogeneity to be included. Having formulated a general doubly non-local model, we tailor to a case study based on the expansion of a wave of proliferating cells that interact through contact inhibition of locomotion (CIL), in which the contact between two cells results in a reversal of their movement direction (repulsion). Assuming within-population heterogeneity with respect to the cell rate of proliferation and/or degree of CIL, we use numerical simulations to reveal the possibility of front-to-back phenotypic structuring in evolving waves. In particular, when there is a proliferation-migration trade-off in which the most proliferative cells have the lowest degree of CIL and vice versa, a wave develops in which cells with the strongest CIL response are concentrated at the front of the wave, while cells with higher proliferation rates are selected towards the wave rear. These numerical results motivate a travelling wave analysis of the model, where we provide a formal mathematical characterisation for the profile of these phenotype-structured travelling waves.}




\maketitle

\section{Introduction}\label{sec1}

Coordinated migration can lead to the collective movement of a broad spectrum of cell types, from bacteria to cancer cells. Consequently, extending our understanding into the interplay between the different elements that dictate cell movement has formed a core current research direction \cite{alert2020physical,buttenschon2020bridging,cheung2025collective,mayor2016front}.

Many factors determine migratory behaviour, including the influence of contact-based interactions between cells: the touching of two cells can lead to the passing of information that alters how the cells subsequently move in relation to each other. Qualitatively, this can result in a range of interaction-types between cells, including both attraction and repulsion. A classic example of the former arises during cell-to-cell adhesion, where the binding between certain cell adhesion molecules, such as E-cadherins, draws cells together; consequently, the downregulation of E-cadherin leads to a loss of cohesion and has been associated with a range of processes that includes cancer invasion \cite{janiszewska2020cell}. Repelling responses, on the other hand, are exemplified by Contact Inhibition of Locomotion (CIL), whereby a contact between two cells results in the temporary cessation of their movement \cite{abercrombie1970contact}, before subsequently moving in opposite directions \cite{carmona2008contact}. As one example, CIL has been observed during the movement of certain neural crest cells, and has therefore been been proposed to play a role in the successful dispersal of these cells across the embryo \cite{carmona2008contact,weissenbruch2025neural}.

Recently, much attention has been paid to the broad phenotypic heterogeneity displayed across superficially similar populations. Rather than each cell exhibiting a more-or-less identical pattern of behaviour, the cells display distinct traits, e.g. in terms of their movement or proliferative capacity. Distributed phenotypic heterogeneity can often be found across collectively invading cellular waves, where cells at the leading edge display distinct behaviour to those in the rear. Often this has been described in terms of ``leaders'' and ``followers'', a terminology that has been applied to neural crest cell populations during development \cite{mclennan2015neural}, as well as epithelial cells during wound healing \cite{vishwakarma2018mechanical} and the variation in cell behaviour observed at the invasive edge of certain cancers \cite{vilchez2021decoding}. As the terms imply, leaders are those considered to drive the invasion, e.g. by enhanced motility or by forging a path for followers. However, while such divisions into two distinct types can be intuitively straightforward, reality is typically much less clear-cut: the heterogeneity can be much more complex, with cells exhibiting a broad spectrum of phenotypes that could also change over time, according to intracellular or extracellular factors. 

Mathematical modelling can provide a controllable framework for exploring how these different factors come together to shape coordinated cell movement. Many continuous-based approaches have relied on the classical construct of advection-diffusion equations, in which the modelling of movement is decomposed into various terms to describe the different components of motion. For contact-based movements, a non-local formulation is often invoked, in which the non-local term integrates the information received from nearby cells into a specific directed movement \cite{painter2024biological}. These models can be extended to the case of heterogeneous populations \cite{potts2019spatial}, 
exhibiting a rich variety of spatio-temporal dynamics 
\cite{giunta2022detecting,giunta2025phylogeny}. A particularly 
successful example has been their application to the modelling of cell sorting dynamics \cite{armstrong2006continuum,carrillo2019population,falco2025nonlocal,gerisch2010mathematical,murakawa2015continuous,painter2015nonlocal,painter2024variations}. Here the cell mixture consists of subpopulations with distinct adhesion and/or repelling properties. However, these models have typically restricted to a maximum of 2 (or sometimes 3) different cell types, whereas, as noted above, phenotypic heterogeneity will often manifest in a broad, quasi-continuous, spectrum. 

In this paper, we explore a modelling framework that incorporates both continuous phenotypic heterogeneity and the influence of contact-based interactions on collectively migrating cell populations. Notably, this requires a blending between models that contain two distinct forms of non-locality: the first to describe the accumulated response to contact-based interactions, and the second to incorporate elements due to continuous phenotypic heterogeneity. In Section 2 we lay out a general framework, before restricting to a simpler form that offers a balance between complexity and analytical tractability. Considering this reduced form, in Section 3 we use numerical simulations to explore the potential structuring within collectively invading cellular waves, where the trait heterogeneity extends across both the strength of their contact-based interaction and their rate of proliferation. In particular, in the presence of a trade-off in which a greater tendency to disperse is associated with lower proliferation (and vice versa), we show an organisation into highly-structured invasion waves, whereby the distinct continous traits are spatially structured across the wave. Exploiting a parameter regime in which this behaviour can be found, in Section 4 we carry out formal travelling wave analysis that recapitulates the numerically-obtained results. In Section 5, we return to the more general model, showing that both the theoretical results of formal analysis and numerical results can be extended to cover such cases. We conclude in Section 6 with a discussion of our key findings.

\section{A phenotype-structured non-local model of contact-induced movements}

\begin{figure}[t!]
\includegraphics[width=\textwidth]{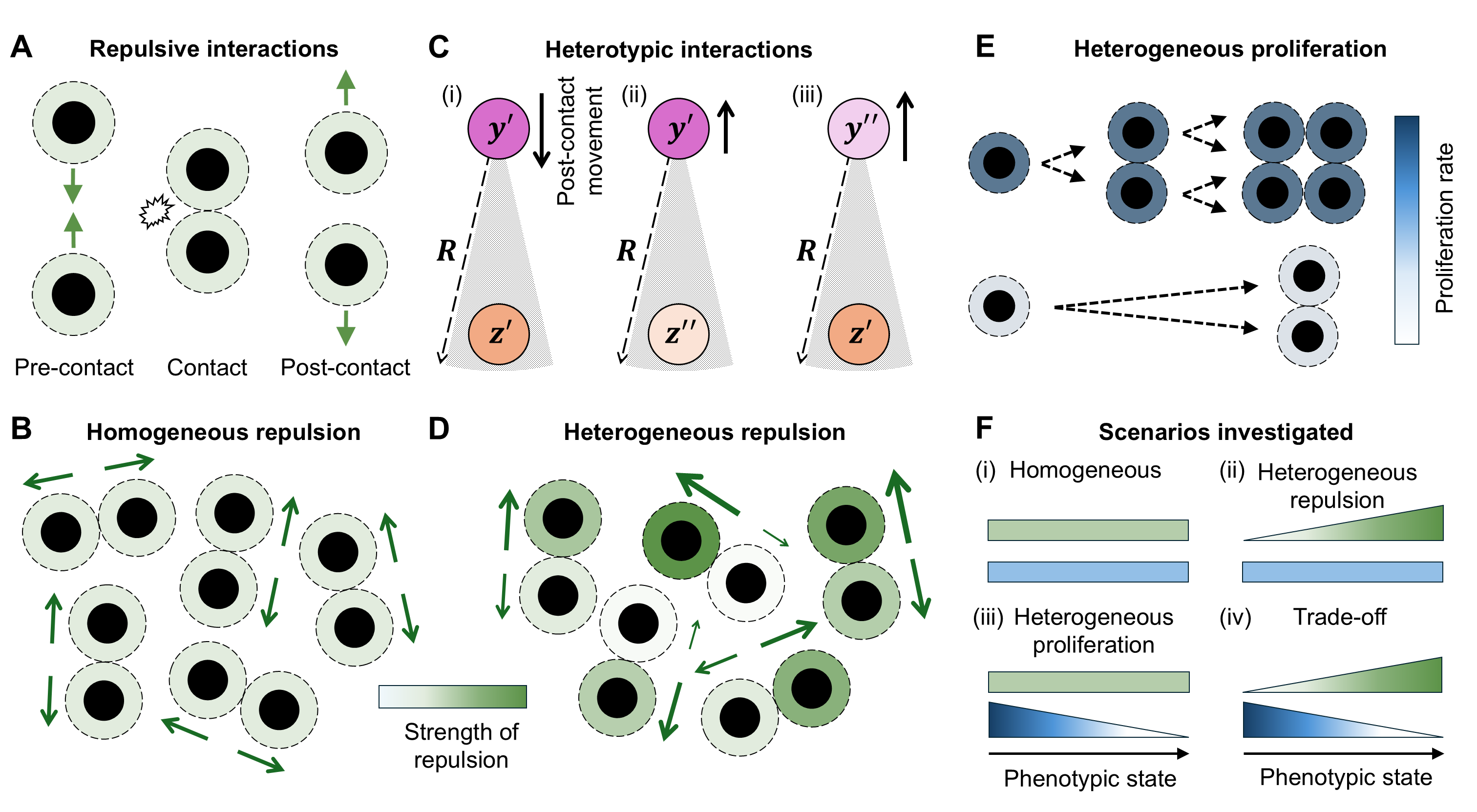}
\caption{(A) Repulsive interactions occur in CIL responses, whereby two colliding cells reverse their movement directions following contact. (B) Under homogeneous repulsion, all cell-cell interactions give rise to the same strength of repulsion. (C) Under heterotypic interactions, the strength and type of response can vary with the phenotype of each of the signalling and receiving cell. For example, suppose (i) a receiving cell of phenotype $y’$ is attracted by a signalling cell of phenotype $z’$, then the same cell (ii) may be repelled by a signalling cell of phenotype $z''$. Similarly, (iii) a receiving cell of phenotype $y''$ may instead be repelled by the signalling cell of phenotype $z’$. (D) Under heterogeneous repulsion, we assume the strength of repulsion experienced by a cell varies according to its phenotypic state. (E) We also assume there may be phenotypic variation in proliferation rate amongst cells. (F) Scenarios investigated: (i) homogeneous, where there is no variation in either the proliferation rate or strength of repulsion according to phenotype; (ii) heterogeneity in repulsion, where the strength of repulsion varies but the rate of proliferation is constant;  (iii) heterogeneity in proliferation, where the strength of repulsion is the same but the rate of proliferation varies; (iv) a repulsion-proliferation trade-off, where phenotypes are such that high rates of proliferation are associated with low repulsion and vice versa.}\label{figure0}
\end{figure}

We first develop a general framework to describe the impact of contact-induced movement responses on collective cell migration for a phenotypically heterogeneous cell population. This framework incorporates the phenomena summarised by the schematics in Figure~\ref{figure0}, and thus requires the combination of two forms of non-local PDE modelling approaches: ``non-local advection-diffusion'' models \cite{painter2024biological} and ``phenotype-structured partial differential equation'' (PS-PDE) models \cite{Lorenzi:2025}. We briefly describe each in turn, before considering their unification. 

\subsection{Non-local advection-diffusion models for contact-induced movement}

Non-local advection-diffusion models can be used to describe how the surrounding physical environment influences movement \cite{painter2024biological}. For cell populations, these models are used to describe the effect of interactions between cells on movement, such as the effects of cell-to-cell adhesion or CIL. Setting $\rho(t,x)$ to be the density of cells at time $t \in [0,\infty)$ and position $x \in \mathbb{R}$, we can formulate a simple model of this type via the following equation:
\beq
\label{eq:nadI}
\partial_t \rho - \partial_x \left(\rho \, \int_{-R}^{R} k_R(s) \rho(x+s)\,{\rm d}s \right) = G(\rho) \rho + D \, \partial^2_{xx} \rho \, , \quad x \in \mathbb{R}\,.
\eeq
This model assumes population growth/loss, with net growth rate function $G(\rho)$, an undirected component to movement (modelled as a Fickian diffusion process with coefficient $D$), and a directed component to movement that describes the effect of cell interactions. The non-local nature of the advective velocity is motivated by the notion that these interactions can occur over some interaction or {\em sensing range} $R$, representing the distances over which cell-to-cell contacts are possible. The function $k_R(s)$ dictates how {\em signalling} cells at position $x+s$ influence the movement of {\em receiving} cells at position $x$, and the integral computes the {\em net} movement response. A simple choice is to set $k_R(s) := \frac{\alpha}{2R}\mbox{sgn} (s)$, where an {\em interaction strength} parameter $\alpha<0$ implies that neighbouring cells have an attracting nature (e.g. cell-to-cell adhesion), while $\alpha > 0$ assumes that they have a repelling nature (e.g. CIL). At this point we note that an alternative non-local advection-diffusion formulation exists (frequently used in the context of modelling animal movement), whereby the advective velocity is instead set by the local gradient of a non-local continuous summation, i.e.
\beq
\label{eq:nadII}
\partial_t \rho - \partial_x \left(\rho \, \partial_x \left( \int_{-R}^{R} w_R(s)\rho(x+s)\, {\rm d}s \right) \right) = G(\rho) \rho + D \, \partial^2_{xx} \rho \, , \quad x \in \mathbb{R}\,.
\eeq
Notably, the forms (\ref{eq:nadI}) and (\ref{eq:nadII}) can be shown to be equivalent given specific choices for the functions $k_R(s)$ and $w_R(s)$. For example, the form (\ref{eq:nadI}) with the choice $k_R(s) := \frac{\alpha}{2R}\mbox{sgn} (s)$ is equivalent to the form (\ref{eq:nadII}) with the choice $w_R(s) := \frac{\alpha}{2R} \left(R - |s|\right)$.

\begin{figure}
\includegraphics[width=\textwidth]{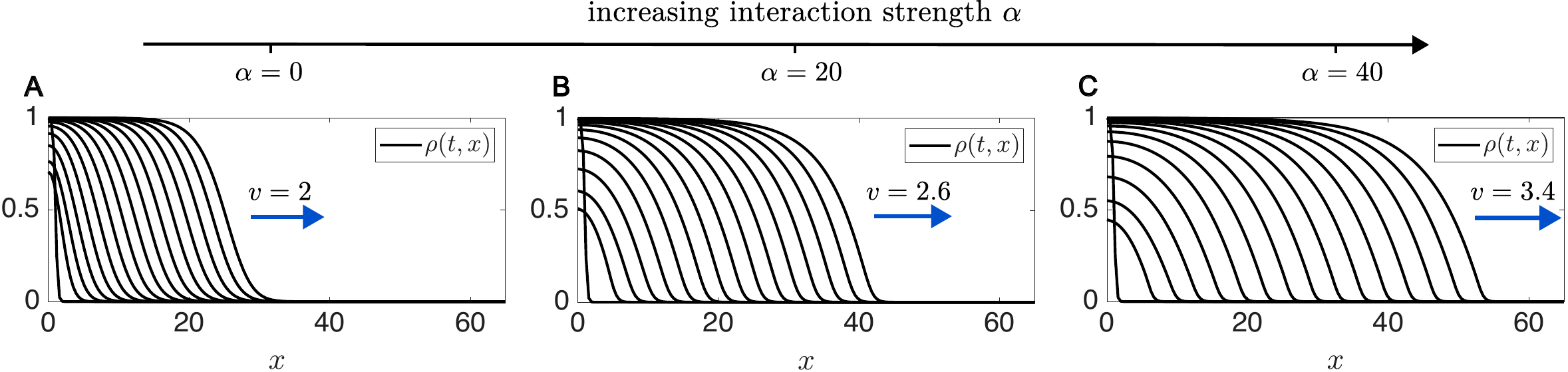}
\caption{Numerical solutions at subsequent times of the non-local advection-diffusion model \eqref{eq:nadI} (equivalently, \eqref{eq:nadII}) with
$k_R(s):=\frac{\alpha}{2R}\operatorname{sgn}(s)$
(or, equivalently, $w_R(s):=\frac{\alpha}{2R}(R-|s|)$ in \eqref{eq:nadII}),
$G(\rho):=\gamma (1-\rho)$ with $\gamma=1$, and $D=1$, for increasing values of the interaction strength parameter $\alpha$, that is:
(A) $\alpha=0$ (whereby the model reduces to the classical Fisher-KPP equation), (B) $\alpha=20$, and (C) $\alpha=40$.
Increasing the value of the interaction strength parameter increases the wave speed. The numerically estimated wave speed $v$ is reported in each panel.} \label{fig1}
\end{figure}

To illustrate how the non-local term can alter macroscopic dynamics, let us consider the classic example of an expanding or invading cell population. Such scenarios occur in a wide variety of biological problems, including bacterial colony expansion, embryonic tissue formation, wound healing, and cancer invasion. Amongst the simplest models to describe such phenomena is the classical Fisher-KPP equation, i.e. (\ref{eq:nadI}) or (\ref{eq:nadII}) with $G(\rho) := \gamma (1 - \rho)$ and the advective terms set to zero. Given suitable initial data, this is well known to yield a travelling wave solution, with minimum wave speed $2\sqrt{D\gamma}$ (see Figure \ref{fig1}A). However, we now assume an additional motility response, whereby the dispersal of cells is enhanced by CIL-based repulsion. We can model this (see also \cite{painter2015nonlocal}) through the choice $k_R(s) := \frac{\alpha}{2R}\mbox{sgn} (s)$
in (\ref{eq:nadI}), where increasing values of $\alpha > 0$ reflect an increased strength of repulsion. We subsequently observe an increase in the speed of wave dispersal according to the value of $\alpha$, see Figures \ref{fig1}B and \ref{fig1}C. In other words, the addition of CIL can enhance the rate of expansion of the cell front.

\subsection{PS-PDE models for phenotypically heterogeneous populations}

An implicit assumption of model (\ref{eq:nadI}) or (\ref{eq:nadII}) is homogeneity of the population: its members have identical growth and movement characteristics. While simple and convenient, assumptions of this nature lie at odds with the significant levels of heterogeneity that can be observed in cellular experiments: cell populations from bacteria \cite{keegstra2022ecological} to cancer cells \cite{vilchez2021decoding} show considerable heterogeneity in their phenotype, such as different movement or growth characteristics. PS-PDE models have become a popular framework to incorporate such population heterogeneity \cite{Lorenzi:2025}: while we continue to use $\rho(t,x)$ to represent the (total) density of cells at position $x$ and time $t$, we now assume the cell population to be further structured according to a phenotype variable $y$, with $n(t,x,y)$ representing the phenotype density of cells, that is, the density of cells at time $t$, position $x$, and with phenotype $y$. Taking, without loss of generality, $y \in [0,1]$, a simple PS-PDE could then have the following form:
\beq
\label{eq:pspde}
\begin{cases}
\partial_t n - \partial_{x} \left(n \, A(\rho, y) \right) = G(\rho,y) n + D \, \partial^2_{xx} n + \beta \, \partial^2_{yy} n \, , \quad (x,y) \in \mathbb{R} \times (0,1)
\\\\
\displaystyle{\rho(t,x) := \int_0^1 n(t,x,y) \, {\rm d}y \, .}
\end{cases}
\eeq
Thus, each of the growth rate function $G$ and advective velocity $A$ can now depend on $y$ and $\rho$ to describe instances in which growth and movement vary with phenotype. Further, cells can potentially change their phenotype, which is simply modelled in the above as a linear diffusion process along the phenotype dimension with coefficient $\beta$, subject to homogeneous Neumann boundary conditions in $y = 0$ and $y=1$. 

\subsection{Phenotype-structured non-local advection-diffusion models for interaction-induced movement in phenotypically heterogeneous populations}
Consequently, while each of the model frameworks described above are non-local, the non-locality has a distinct flavour: in space for (\ref{eq:nadI}) or (\ref{eq:nadII}) and in phenotype for (\ref{eq:pspde}). Our aim now is to combine these two frameworks and then use the resulting doubly non-local model to explore the dynamics within a simple setting, namely for an invading cell population case as described above. To this end, we will consider a phenotype-structured population where $n(t,x,y)$ again denotes the cell phenotype density and $\rho(t,x)$ the (total) cell density. 
Following the assumptions of (\ref{eq:nadI}), we suppose that the directed movement of receiving cells at position $x$ is dictated by interactions with signalling cells within some sample range $R$. 

Since the cell population is now assumed to be structured across some phenotypic state space, it is conceivable that the interaction will be different according to the phenotypes of both the signaller and the receiver (see Figure~ \ref{figure0}C). In the case of adhesion, as an example, the strength of interaction will depend on the number of adhesive bonds that form between two cells, which in turn will depend on the expression levels of adhesion molecules within the two cells. Since the expression of adhesion molecules can be associated to the phenotypic state of the cells, it is therefore natural to assume that the interaction strength varies according to the phenotypes of the signaller and receiver. 

Given this, we introduce the interaction function $k_R(s,y,q)$ to describes how the interaction between a receiving cell of phenotype $y$ at position $x$ and a signalling cell of phenotype $q$ at position $x+s$ influences the movement of the receiver. The combined model is given as
\beq
\label{eq:nadpsede1}
\begin{cases}
\displaystyle{\partial_t n - \, \partial_x \left(n\,\int_{-R}^{R} \int_{0}^1  k_R(s,y,q)n(t,x+s,q)\, {\rm d}q \, {\rm d}s    \right) = G(\rho,y) n + D \, \partial^2_{xx} n + \beta \, \partial^2_{yy} n \, , \quad (x,y) \in \mathbb{R} \times (0,1)}
\\\\
\displaystyle{\rho(t,x) := \int_0^1 n(t,x,y) \, {\rm d}y \, .}
\end{cases}
\eeq
Notably, the non-local advective velocity is no longer a (relatively) straightforward integration over the (total) cell density across the sensing region. Rather, it is now a double integration across all cell phenotypes and across the sensing region. The function $k_R(s,y,q)$ can be tailored to encompass a wide range of possibilities. For example, $k_R(s,y,q)$ could range from positive to negative if cells of phenotype $y$ are repelled by cells with a phenotype $q'$ (i.e. $k_R(s,y,q') > 0)$ but cells of phenotype $y$ are attracted by cells with a phenotype $q''$ (i.e. $k_R(s,y,q'') < 0$). Other possibilities for $k_R$ could include a dependency on the distance between the cell phenotypes, that is, $k_R(s,y,q) \equiv k_R(s,|y-q|)$, for instance to describe a situation in which interactions are more likely if the cells have similar phenotypes.

While we note the wide flexibility of this framework, we also note that further assumptions can allow the extraction of a simpler model. In particular, let us suppose that a receiving cell of some phenotype 
$y$ reacts equally to signalling cells of any other phenotype, that is, we assume $k_R(s,y,q) \equiv k_R(s,y)$. Effectively, this considers that the receiving cell can have a distinct response according to its own phenotype, but that it is unable to differentiate (or detect) the phenotype of the signalling cell. Specifically, we choose $k_R(s,y,q) \equiv k_R(s,y) := \frac{\alpha(y)}{2R} \mbox{sgn} (s)$, where $\alpha(y) > 0$ implies that a cell of phenotype $y$ is equally repelled by all other cells, and $\alpha(y) < 0$ implies that a cell of phenotype $y$ is equally attracted by all other cells. This simplifies (\ref{eq:nadpsede1}) to the form
\beq
\label{eq:nadpsede2}
\begin{cases}
\displaystyle{\partial_t n - \, \alpha(y) \partial_x \left(n \, \frac{1}{2R}\int_{-R}^{R} \mbox{sgn} (s) \rho(t,x+s)\, {\rm d}s \right) = G(\rho,y) n + D \, \partial^2_{xx} n + \beta \, \partial^2_{yy} n \, , \quad (x,y) \in \mathbb{R} \times (0,1)}
\\\\
\displaystyle{\rho(t,x) := \int_0^1 n(t,x,y) \, {\rm d}y \, ,}
\end{cases}
\eeq
which recovers a model wherein the non-local advective velocity derives from a single integration over space. 

We note that the same principles could have been applied to combine (\ref{eq:nadII}) and (\ref{eq:pspde}). In the general setting, we would introduce the weight function $w_R(s,y,q)$ for the interaction between the receiving cell of phenotype $y$ and a signalling cell of phenotype $q$, and extend (\ref{eq:nadII}) to
\beq
\label{eq:nadpsede3}
\begin{cases}
\displaystyle{\partial_t n - \partial_x \left(n \, \partial_x \left( \int_{-R}^{R} \int_{0}^1  w_R(s,y,q)n(t,x+s,q) \, {\rm d}q \, {\rm d}s \right) \right) = G(\rho,y) n + D \, \partial^2_{xx} n + \beta \, \partial^2_{yy} n \, , \quad (x,y) \in \mathbb{R} \times (0,1)}
\\\\
\displaystyle{\rho(t,x) := \int_0^1 n(t,x,y) \, {\rm d}y \, .}
\end{cases}
\eeq
With the equivalent simplification leading from \eqref{eq:nadpsede1} to \eqref{eq:nadpsede2} (i.e. supposing that cells react differently but do not differentiate between other cells), the choice $w_R(s,y,q) \equiv w_R(s,y) := \frac{\alpha(y)}{2R} \left(R-|s|\right)$ reduces \eqref{eq:nadpsede3} to
\beq
\label{eq:nadpsede4}
\begin{cases}
\displaystyle{\partial_t n - \alpha(y) \, \partial_x \left(n \, \partial_x \left(\frac{1}{2R}\int_{-R}^{R} \left(R-|s|\right) \rho(t,x+s)\, {\rm d}s \right) \right) = G(\rho,y) n + D \, \partial^2_{xx} n + \beta \, \partial^2_{yy} n \, , \quad (x,y) \in \mathbb{R} \times (0,1)}
\\\\
\displaystyle{\rho(t,x) := \int_0^1 n(t,x,y) \, {\rm d}y \, .}
\end{cases}
\eeq

\subsection{Outline}
In light of the above considerations, in this paper we focus on phenotype-structured non-local advection-diffusion models for interaction-induced movement in phenotypically heterogeneous populations in the form of the following non-local PDE
\beq
\label{eq:model}
\begin{cases}
\partial_t n - \alpha(y) \, \partial_x \left(n \, v_R(\rho) \right) = G(\rho,y) n + D \, \partial^2_{xx} n + \beta \, \partial^2_{yy} n \, , \quad (x,y) \in \mathbb{R} \times (0,1)
\\\\
\displaystyle{\rho(t,x) := \int_0^1 n(t,x,y) \, {\rm d}y \, ,}
\end{cases}
\eeq
complemented by one of the following definitions for the non-local advective velocity $v_R(\rho)$
\beq
\label{def:VR1}
v_R(\rho) := \frac{1}{2R}\int_{-R}^{R} \mbox{sgn} (s) \rho(t,x+s)\, {\rm d}s
\eeq
or
\beq
\label{def:VR2}
v_R(\rho) := \partial_x \left(\frac{1}{2R} \, \int_{-R}^{R} \left(R-|s|\right) \rho(t,x+s)\, {\rm d}s \right) \, ,
\eeq
which correspond to~\eqref{eq:nadpsede2} and~\eqref{eq:nadpsede4}, respectively. At the boundaries $y = 0$ and $y=1$ we will impose homogeneous Neumann boundary conditions.

As a test study for the model defined by the non-local PDE~\eqref{eq:model} complemented by definition~\eqref{def:VR1} regarded as a phenotypically heterogeneous extension of the modelling of cell colony expansion performed for Figure \ref{fig1}, we first conduct numerical exploration investigating different forms of the model functions conforming to the different scenarios summarised by the schematic in Figure~\ref{figure0}F. 

To direct the simulations in a manner that makes it possible to integrate numerical results with theoretical results of formal analysis, we then consider a particular rescaled version of this model. Specifically, we introduce a parameter $\e \in \mathbb{R}^+$, consider the time scaling $t \to t/\e$, and use the notation $n_{\e}(t,x,y)\equiv n(\frac{t}{\e},x,y)$. Moreover, building upon~\cite{Lorenzi:2024,Lorenzi:2022,Lorenzi:2021}, we focus on a biological scenario that corresponds to the following parameter regime:
$$
\alpha(y) \to \e \alpha(y) \,, \quad D \to \e^2 \,, \quad \beta \to \e^2 \,.
$$
In this regime, the dynamic of the cell phenotype density $n_{\e}(t,x,y)$ is governed by the following rescaled model:
\beq
\label{eq:modeleps}
\begin{cases}
	\e \, \partial_t n_{\e} - \e \, \alpha(y) \, \partial_x \left(n_{\e} \, v_R(\rho_\e) \right) = G(\rho_{\e},y) n_{\e} + \e^2 \, \partial^2_{xx} n_{\e} + \e^2 \, \partial^2_{yy} n_{\e} \, , \quad (x,y) \in \mathbb{R} \times (0,1)
	\\\\
	\displaystyle{\rho_{\e}(t,x) := \int_0^1 n_{\e}(t,x,y) \, {\rm d}y \, .}
\end{cases}
\eeq
Note that, under the customary assumption of $\e$ being a small parameter, the above scaling of time and coefficients corresponds to an investigation into the large time behaviour of solutions for a scenario in which cell dynamics are dominated by cell proliferation and death, and contact-induced movement has a stronger impact on cell dynamics than both undirected cell movement and phenotypic changes.

\section{Numerical simulations of phenotypically heterogeneous cell colony expansion}
\label{sec:basecase}
We focus on a phenotype-structured population of cells that proliferates and disperses in order to expand into a surrounding (unpopulated) region. As in the scenario of cell colony expansion considered in Figure \ref{fig1}, we assume that the rate of cell dispersal can be enhanced through CIL responses between cells, but where the strength of repulsion is now dependent on the phenotypic state. 

To this end, we consider the non-local PDE~\eqref{eq:model} complemented by definition~\eqref{def:VR1} where, to impose repelling interactions, $\alpha(y)$ is taken to be a non-negative function of the cell's phenotype. As noted earlier, an equivalent model can be derived by using the non-local PDE~\eqref{eq:model} complemented by definition~\eqref{def:VR2}. Furthermore, we assume that the phenotype of a cell can also affect its rate of proliferation. 

The results of numerical simulations of this model with $D=\beta=1$ (i.e. the rescaled non-local PDE~\eqref{eq:modeleps} with $\e=1$) are compared and contrasted with those of the corresponding model given by the rescaled non-local PDE~\eqref{eq:modeleps} with $\e<1$. 

\subsection{Phenotype-dependent functions}
Following previous studies, e.g. as in~\cite{Lorenzi:2022,Lorenzi:2021}, we will consider growth terms of the form
\beq
\label{ass:G}
G(\rho,y) := r(y) - \rho \, .
\eeq
Here the non-negative function $r(y)$ describes the per capita proliferation rate of cells with phenotype $y$. Note that definition~\eqref{ass:G} describes a phenotypic extension of a logistic growth-like form \cite{verhulst1838}, by which we mean it includes a carrying capacity effect whereby the growth of each phenotype is limited according to the (total) cell density.

The modelling scenario therefore assumes that phenotype dependency can affect two key attributes: the strength of CIL-induced dispersal and the rate of cell proliferation. To explore how these separately and collectively impact on cell colony expansion, we will consider functions $\alpha(y)$ and $r(y)$ that are either constant or monotonic. Hence, for $\alpha(y)$ we take either
\beq
\label{ass:alpha0}
\alpha(y) \equiv \alpha_0 \in \mathbb{R}^+
\eeq
or
\beq
\label{ass:alphay}
\alpha(y) := \alpha_0 \, \hat{\alpha}(y) \, , \quad \hat{\alpha}(0) = 0 \, , \quad \dfrac{{\rm d} \hat{\alpha}}{{\rm d}y}>0 \, .
\eeq
Likewise, for $r(y)$ we take either
\beq
\label{ass:r0}
r(y) \equiv r_0 \in \mathbb{R}^+
\eeq
or
\beq
\label{ass:ry}
r(y) := r_0 \, \hat{r}(y) \, , \quad \hat{r}(1) = 0 \, , \quad \dfrac{{\rm d} \hat{r}}{{\rm d}y}<0 \, .
\eeq
In particular, we will consider the following four scenarios (see the schematic in Figure~\ref{figure0}F):
\begin{itemize}
	\item {\em {Homogeneous.}} We assume each of $\alpha(y)$ and $r(y)$ are constant functions, i.e. they are defined via~\eqref{ass:alpha0} and~\eqref{ass:r0}, respectively. We note that this effectively reduces the cell population to be phenotypically homogeneous, and therefore analogous to the scenario considered in Figure \ref{fig1}.
	\item {\em {Heterogeneous proliferation.}} We assume that the phenotypic state only alters the proliferation rate of cells. Specifically, we define $\alpha(y)$ via~\eqref{ass:alpha0} and $r(y)$ via~\eqref{ass:ry}. Thus, cells with phenotype $y=0$ have the highest proliferation rate, while cells with phenotype $y=1$ have negligible proliferation.
	\item {\em {Heterogeneous repulsion.}} We assume that the phenotypic state only alters the degree of repulsion-induced dispersal. Specifically, we define $\alpha(y)$ via~\eqref{ass:alphay} and $r(y)$ via~\eqref{ass:r0}. Hence, cells with phenotype $y=0$ exhibit negligible repulsion-induced dispersal, while cells with phenotype $y=1$ exhibit the highest degree of repulsion-induced dispersal.	
	\item {\em {Repulsion-proliferation trade-off.}} We consider dual trait variation. Specifically, the degree of repulsion-induced dispersal and the proliferation rate vary according to a repulsion-proliferation trade-off: cells with a high proliferation rate exhibit a low degree of repulsion-induced dispersal, and vice versa. To this end, we define $\alpha(y)$ via~\eqref{ass:alphay} and $r(y)$ via~\eqref{ass:ry}. We note that such a trade-off would be particularly relevant if, say, the activation of the molecular pathways that lead to proliferation required a temporary suppression of those that control movement, such as CIL. 
\end{itemize}

As a final remark on forms for the phenotype-dependent functions in definitions~\eqref{ass:alphay} and~\eqref{ass:ry}, for simulations we will set (without loss of generality)
\beq
\label{def:alpharhat}
\hat{\alpha}(y) := y \, , \quad \hat{r}(y) := 1-y \, .
\eeq

\subsection{Main results}
\begin{figure}
\includegraphics[width=0.97\textwidth]{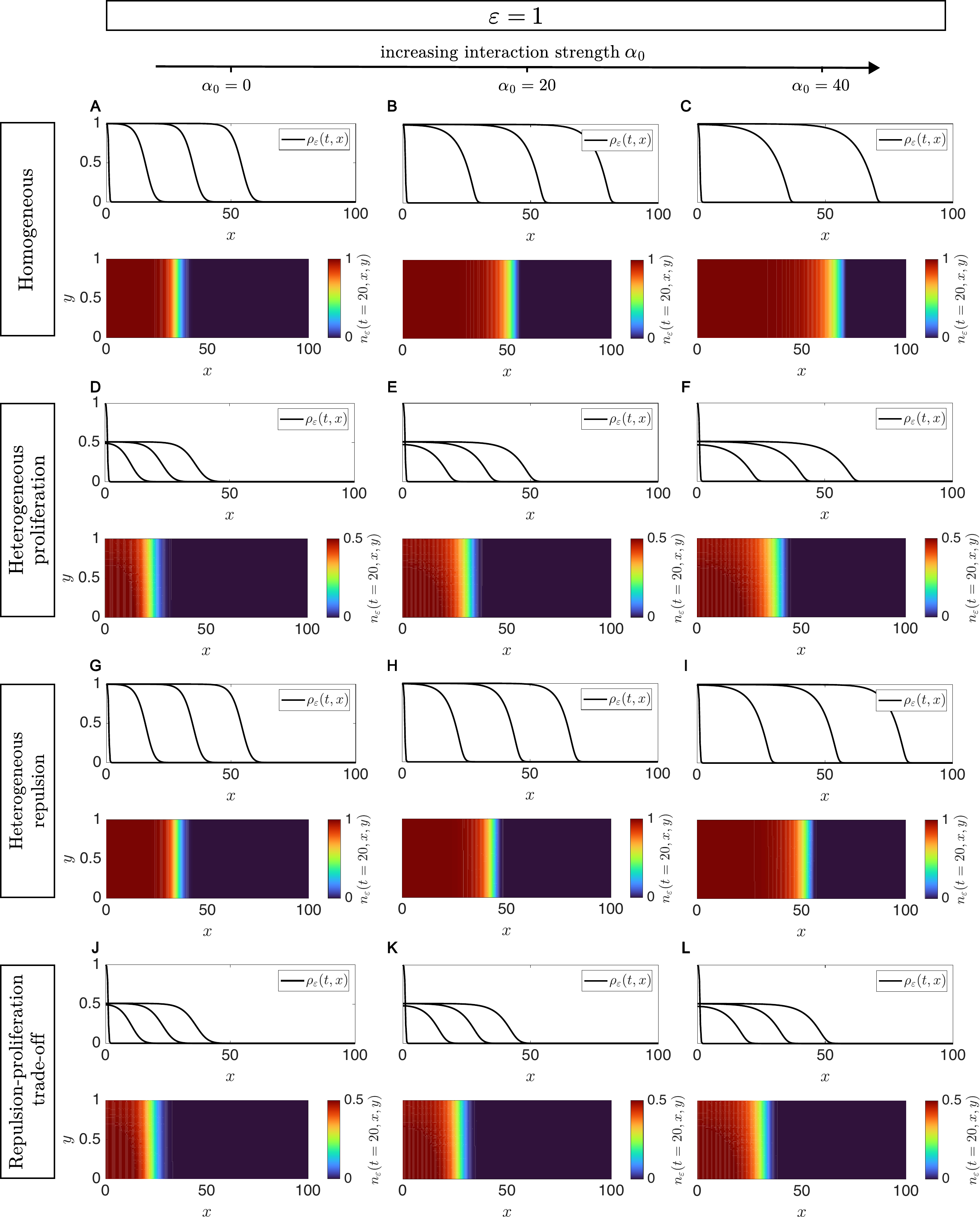}
	\caption{Numerical solutions of the non-local PDE~\eqref{eq:model} with $D=\beta=1$ (i.e. the rescaled non-local PDE~\eqref{eq:modeleps} with $\e=1$) complemented by definitions~\eqref{def:VR1} and~\eqref{ass:G}, for the four different scenarios under study, as specified in the text boxes on the left, for increasing values of the interaction strength parameter $\alpha_0$, that is: (A, D, G, J) $\alpha_0 = 0$, (B, E, H, K) $\alpha_0 = 20$, and (C, F, I, L) $\alpha_0 = 40$. For each scenario, the top sub-panels display the plots of the (total) cell density $\rho(t,x)$ (i.e. $\rho_\varepsilon(t,x)$ with $\e=1$) (solid black lines) at times $t \in \{0, 10, 20, 30\}$. In panel (C), the plot at $t=30$ is not displayed because the wave has already propagated beyond the computational domain. Moreover, the bottom sub-panels display the plots of the cell phenotype density $n(t,x,y)$ (i.e. $n_\varepsilon(t,x,y)$ with $\e=1$) at time $t = 20$. All simulations are performed taking $x \in [0,L]$, with $L = 100$, under zero-flux boundary conditions and the initial condition $n(0,x,y) \equiv n_0(x) :=\tfrac12\!\left(1-\tanh\!\left(\frac{x-1}{0.3}\right)\right)$.} \label{Fig_epsilon1}
\end{figure}

A summary of the main results of numerical simulations of the non-local PDE~\eqref{eq:model} with $D=\beta=1$ (i.e. the rescaled non-local PDE~\eqref{eq:modeleps} with $\e=1$) complemented by definitions~\eqref{def:VR1} and~\eqref{ass:G}, under the four different scenarios previously outlined, is provided by the plots in Figure~\ref{Fig_epsilon1}. 

As expected, for the homogeneous scenario the simulation results recapitulate those for the unstructured non-local advection-diffusion model~\eqref{eq:nadI} displayed in Figure \ref{fig1}. Specifically, we observe a wave-like expansion of the cell population in which the rate of expansion increases with the degree of CIL-based repulsion. In the absence of phenotype dependency in either proliferation or dispersal, the population remains homogeneously distributed across the phenotype state space (see Figure \ref{Fig_epsilon1}A--C). 

While we continue to observe solutions that exhibit a wave-type behaviour, their shape and form can become subtly altered with the introduction of phenotype variation into the proliferation rate and/or the degree of repulsion-induced dispersal. With heterogeneity only in the proliferation rate (see Figure~\ref{Fig_epsilon1}D-F), the (total) cell density behind the wavefront is substantially reduced: phenotypes with a low proliferation rate are less `competitive' than those with high proliferation, resulting in a reduced carrying capacity for the (total) cell density. The fact that phenotypes with low proliferation rates retain a significant presence can be mainly attributed, under the chosen values of the model parameters, to relatively frequent phenotype switching -- i.e. cells exhibiting phenotypes with a competitive advantage switching to a less proliferative state. Nevertheless, the wave profile indicates a subtle phenotype structuring, with high-proliferation phenotypes retaining a stronger presence in the structuring of the wave profile.

For the non-local PDE~\eqref{eq:model}, the introduction of phenotypic heterogeneity in the degree of contact-induced dispersal does not substantially alter the cell dynamics (see Figure~\ref{Fig_epsilon1}G-I), when compared to the homogeneous case. While phenotypes with higher degrees of repulsion could be expected to disperse faster, this `advantage' is quickly overwhelmed by phenotype switching and the constant proliferation rate: these act to propagate the wave in a seemingly homogeneous manner. 

Introducing dual trait variation in the repulsion–proliferation trade-off scenario (see Figure~\ref{Fig_epsilon1}J-L) leads to a substantial reduction in (total) cell density and an accumulation of cells with a highly proliferative phenotypes at the back of the wave, consistently with what observed in the heterogenous proliferation scenario. This suggests that the observed behaviour is primarily driven by heterogeneity in proliferation, as heterogeneity in repulsion-induced dispersal alone has only a minor impact on the cell dynamics compared with the homogeneous case.

\begin{figure}
\includegraphics[width=0.97\textwidth]{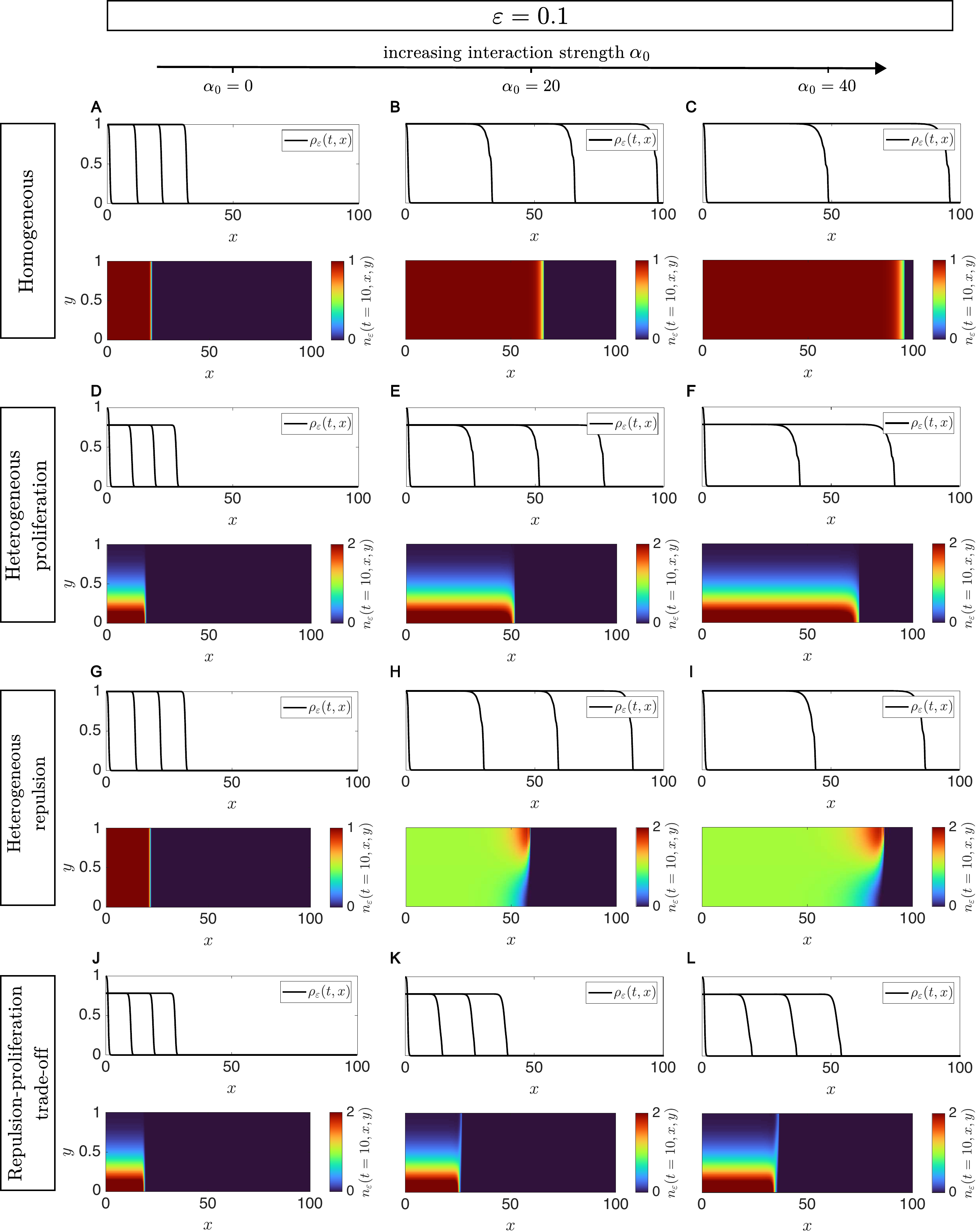}
	\caption{Numerical solutions of the rescaled non-local PDE~\eqref{eq:modeleps} with $\e=0.1$ complemented by definitions~\eqref{def:VR1} and~\eqref{ass:G}, for the four different scenarios under study, as specified in the text boxes on the left, for increasing values of the interaction strength parameter $\alpha_0$, that is: (A, D, G, J) $\alpha_0 = 0$, (B, E, H, K) $\alpha_0 = 20$, and (C, F, I, L) $\alpha_0 = 40$. For each scenario, the top sub-panels display the plots of the (total) cell density $\rho_\varepsilon(t,x)$ (solid black lines) at times $t \in \{0, 5, 10, 15\}$. In panels (C, F, I), the plot at $t=15$ is not displayed because the wave has already propagated beyond the computational domain. Moreover, the bottom sub-panels display the plots of the cell phenotype density $n_\varepsilon(t,x,y)$ at time $t = 10$. All simulations are performed taking $x \in [0,L]$, with $L = 100$, under zero-flux boundary conditions and the initial condition $n(0,x,y) \equiv n_0(x) :=\tfrac12\!\left(1-\tanh\!\left(\frac{x-1}{0.3}\right)\right)$.}\label{Fig_epsilon01}
\end{figure}

We compare and contrast these results with those for the rescaled non-local PDE~\eqref{eq:modeleps} with $\e=0.1$, see Figure~\ref{Fig_epsilon01}. Since $\e<1$, each of the two components linked directly to phenotype variability (i.e. the proliferation rate and the degree of repulsion-induced dispersal) have a greater weighting compared to the other model terms, so that we intuitively expect a stronger impact of the phenotypic heterogeneity. Correspondingly, we now observe significant differences between the various wave profiles and their phenotypic structuring.

Compared to the (expected) homogeneous structuring observed under the homogeneous scenario (see Figure~\ref{Fig_epsilon01}A--C), heterogeneity in the proliferation rate leads to the emergence of a highly structured profile in the rear of the wave (see Figure~\ref{Fig_epsilon01}D--F). In the wave rear, the most proliferative phenotypes outcompete the least proliferative phenotypes, leading to the quasi-elimination of the latter and a wave rear dominated by highly proliferative cells.

In contrast, when heterogeneity is confined to the degree of contact-induced dispersal, we observe the emergence of a homogeneous structuring in the rear of the wave (see Figure \ref{Fig_epsilon01}G--I). In the wave rear, now all phenotypes have the same proliferation rate, and hence the same competitive advantage. Consequently, the population in the rear evolves towards a homogeneous structuring across phenotypes. However, we do now observe a persisting heterogeneity at the front of the wave. In fact, at the wave front, those phenotypes displaying higher degrees of contact-induced dispersal are considerably more effective at dispersing into the unpopulated regions ahead of the wave. The result is a dominating sub-population of cells with higher degrees of contact-induced dispersal that tracks the position of the wavefront.

Fusing the two heterogeneities in the form of repulsion-proliferation trade-off combines the observations when each form of heterogeneity was considered separately. Specifically, we observe the formation of a wave profile with a clear and persistent front-to-back structuring (see Figure~\ref{Fig_epsilon01}J--L). At the leading edge of the wave, the dominating phenotype corresponds to that of cells displaying higher degrees of contact-induced dispersal which, despite their lower proliferation rate, are more effective at dispersing ahead of the wave. On the other hand, the rear of the wave is dominated by phenotypes with high proliferation (and low dispersal) rates, as a result of their corresponding competitive advantage.

\section{Phenotype-structured travelling waves}
\label{sec:formalanalysis}
As discussed in the previous section, the results of numerical simulations of the model defined by the rescaled non-local PDE~\eqref{eq:modeleps} with $\e<1$ complemented by definitions~\eqref{def:VR1} and \eqref{ass:G}, presented in Figure~\ref{Fig_epsilon01}, indicate that, in the repulsion-proliferation trade-off scenario (i.e. under assumptions~\eqref{ass:alphay} and~\eqref{ass:ry}), phenotypically heterogeneous waves of invasion emerge. Here,  cells displaying higher degrees of contact-induced dispersal (i.e. cells of phenotypes closer to $y=1$) are found towards the leading edge of the wave, while cells with higher proliferation rates (i.e. cells of phenotypes closer to $y=0$) are selected towards the wave rear. In this section, considering the asymptotic regime $\e \to 0$, we complement these results by investigating, through formal analysis and additional numerical simulations, phenotype-structured travelling wave solutions, wherein the locally prevailing cell phenotype increases monotonically from $0$ to $1$ moving from the rear to the leading edge of the wave. 

\subsection{Formal analysis}
We seek travelling wave solutions of the rescaled non-local PDE~\eqref{eq:modeleps} complemented by definitions~\eqref{def:VR1} and \eqref{ass:G}, under assumptions~\eqref{ass:alphay} and~\eqref{ass:ry}, that exhibit phenotype structuring. These are solutions of the following form
$$
n_{\e}(t,x,y) \equiv n_{\e}(z,y) \, , \quad z = x-c \, t \, , \quad c \in \mathbb{R}^+ \, ,
$$
where $c$ is the wave speed. Substituting this ansatz into~\eqref{eq:modeleps} and rearranging terms we obtain 
	\begin{equation}	
\label{eq:modelepsTW}
		\begin{cases}
			\displaystyle{- \e^2 \, \partial^2_{zz} n_{\e} - \e \, c \, \partial_z n_{\e} - \e \, \alpha(y) \, \partial_z \left(n_{\e} \,  v_R(\rho_{\e})  \right) = G(\rho_\e,y) \, n_\e + \e^2 \partial_{yy}^2 n_{\e}} \, , \quad (z,y) \in \mathbb{R} \times (0,1)
\\\\
\displaystyle{\rho_{\e}(z) := \int_0^1 n_{\e}(z,y) \, {\rm d}y \, .}

		\end{cases} 
	\end{equation}
	
Building on previous studies of concentration phenomena in phenotype-structured partial differential equations, see the seminal papers~\cite{barles2009concentration,Diekmann:2005,lorz2011dirac,perthame2008dirac}, and phenotypic structuring across travelling waves in space- and phenotype-structured partial differential equations, see the recent review~\cite{Lorenzi:2025} and references therein, we make the following Hopf-Cole transformation~\cite{Barles:1990,Evans:1989,Fleming:1986}:
		\begin{equation}
		\label{ansatz}
		n_{\e}(z, y)=e^{\frac{u_{\e}(z, y)}{\e}} \, .
	\end{equation}
		Moreover, we denote by $\rho(z)$ and $u(z,y)$ the leading-order terms of the asymptotic expansions for $\rho_{\e}(z)$ and $u_{\e}(z,y)$ as $\e \to 0$. 

\subsubsection{Concentration phenomena along travelling waves} Considering $z \in \mathbb{R}$ such that $\rho(z)>0$, i.e. $z \in \operatorname{Supp}(\rho)$, substituting the ansatz~\eqref{ansatz} and the definition~\eqref{ass:G} into the equation~\eqref{eq:modelepsTW} for $n_{\e}$ and letting $\e \to 0$ we formally obtain the following Hamilton-Jacobi equation for $u(z, y)$:
	\begin{equation}
	\label{travelling1A}
		- c \, \partial_z u - \left(\partial_{z}u \right)^2 -  \alpha(y) \, v_R(\rho) \, \partial_z u = \left(r(y) -\rho\right) + \left(\partial_y u\right)^2 \, , \quad \ (z, y) \in \operatorname{Supp}(\rho) \times (0, 1) \, .
		\end{equation}	

When $\rho_{\e}(z) < \infty$ for all $\e >0$ and $\rho(z) < \infty$ for all $z \in \mathbb{R}$, if $u_{\e}(z, y)$ is a strictly concave function of $y$, with a unique non-degenerate maximum point at $\bar{y}_{\e}(z)$, and $u(z, y)$ is also a strictly concave function of $y$, with a unique non-degenerate maximum point at $\bar{y}(z)$, letting $\e \to 0$ in \eqref{ansatz} formally gives the constraint 
	\begin{equation}
		\label{constraint_2A}
		u(z, \bar{y}(z))=  \max _{y \in[0, 1]} u(z, y) = 0 \, , \quad z \in \operatorname{Supp}(\rho) \, .
	\end{equation}
In fact, if it was $u(z, \bar{y}(z))>0$ then $\rho_{\e}(z) \to \infty$ as $\e  \to 0$ and thus it could not be that $\rho(z) < \infty$, whereas if it was $u(z, \bar{y}(z))<0$ then $\rho_{\e}(z) \to 0$ as $\e  \to 0$ and thus it could not be that $\rho(z)>0$.

Moreover, from~\eqref{constraint_2A}, since $\displaystyle{u(z, \bar{y}(z))=  \max _{y \in[0, 1]} u(z, y)}$ and $u(z, \bar{y}(z))=0$ for all $z \in \operatorname{Supp}(\rho)$, it formally follows that 
\begin{equation}
		\label{condition_x_and_t}
		\partial_y u(z,\bar{y}(z)) = 0  \quad \text{and} \quad \partial_z u(z,\bar{y}(z)) = 0 \, , \quad z \in \operatorname{Supp}(\rho) \ .
	\end{equation}
	
Finally, the constraint~\eqref{constraint_2A} also implies that, in the asymptotic regime $\e \to 0$, $n_{\e}(z,y)$ concentrates on the singleton set $\{\bar{y}(z)\}$ for all $z \in \operatorname{Supp}(\rho)$. This along with the fact that $\rho_{\e}(z) := \int_{0}^1 n_{\e}(z,y) \, {\rm d}y$ converges to $\rho(z)$ as $\e \to 0$ formally give 
\begin{equation}
\label{eq:convtodirac}
n_{\varepsilon}(z,y) \xrightharpoonup[\varepsilon \rightarrow 0]{} \rho(z) \, \delta_{\bar{y}(z)}(y) \quad \text{weakly in measures},
\end{equation} 
where $\delta_{\bar{y}(z)}(y)$ is the Dirac delta centred at $y=\bar{y}(z)$. The result~\eqref{eq:convtodirac} indicates that concentration phenomena emerge for $\varepsilon \rightarrow 0$, i.e. $n_{\varepsilon}(z,y)$ becomes concentrated as a weighted Dirac mass along the $y-$dimension. The concentration point $y=\bar{y}(z)$ (i.e. the centre of the Dirac mass) can thus be biologically interpreted as the locally prevailing cell phenotype at position $z$ along the front, while the weight $\rho(z)$ is the (total) cell density at position $z$ along the front.

		
\subsubsection{Expression of  $\rho(z)$ and differential equation for $\bar{y}(z)$} Evaluating equation \eqref{travelling1A} at $\bar{y}(z)$, and using \eqref{constraint_2A} and \eqref{condition_x_and_t}, we find the following expression of $\rho$:
	\begin{equation}
		\label{rhogen}
		\rho(z)=r\left(\bar{y}(z)\right) \, , \quad z \in \operatorname{Supp}(\rho) \, .
	\end{equation}
	
Furthermore, differentiating equation~\eqref{travelling1A} with respect to $y$ yields
$$
- c \, \partial^2_{zy} u  - 2 \, \partial_{z}u \, \partial^2_{zy}u - \frac{{\rm d} \alpha(y)}{{\rm d}y} \, v_R(\rho) \, \partial_z u -  \alpha(\bar{y}) \, v_R(\rho) \, \partial^2_{zy} u = \frac{{\rm d} r(y)}{{\rm d}y} +2 \, \partial_y u \, \partial^2_{yy} u \, , \quad \ (z, y) \in \operatorname{Supp}(\rho) \times (0, 1) \, .
$$
Evaluating the above equation at $\bar{y}(z)$ and using conditions~\eqref{condition_x_and_t} we obtain
	\begin{equation}
		\label{d_ty_2A}
		- \left[c +  \alpha(\bar{y}(z)) \, v_R(\rho) \right] \partial^2_{zy} u(z, \bar{y}(z)) = \dfrac{{\rm d} r}{{\rm d}y}( \bar{y}(z)) \, , \quad \ z \in \operatorname{Supp}(\rho) \, .
	\end{equation}
Then, differentiating the first condition of \eqref{condition_x_and_t} with respect to $z$, and using the fact that $\partial_{yy}^2 u(z, \bar{y}(z)) < 0$, since $\bar{y}(z)$ is the unique non-degenerate  maximum point of $u(z,y)$, formally gives 
$$
\partial_{zy}^2 u(z, \bar{y}(z))+\partial_{yy}^2 u(z, \bar{y}(z)) \, \bar{y}'(z)=0 \; \Rightarrow \; \, \bar{y}'(z)  = \dfrac{-\partial_{zy}^2 u(z, \bar{y}(z))}{ \partial_{yy}^2 u(z, \bar{y}(z))} , \quad z \in \operatorname{Supp}(\rho) \, .
$$
Finally, substituting the expression of $- \partial^2_{zy} u(z, \bar{y}(z))$ given by~\eqref{d_ty_2A} into the above equation, rearranging terms, and recalling the expression~\eqref{rhogen} of $\rho(z)$ formally leads to the following differential equation for $\bar{y}$
	\begin{equation}
		\label{transport_equation_bar_y}
		\begin{cases}
	\left[c + \alpha(\bar{y}(z)) \, v_R(\rho)  \right] \,\bar{y}'(z)  = \dfrac{1}{\partial_{yy}^2 u(z, \bar{y}(z))} \, \dfrac{{\rm d} r}{{\rm d}y}(\bar{y}(z)) \, ,  
	\\\\
	\rho(z)=r\left(\bar{y}(z)\right) \, ,
	\end{cases}
	z \in \operatorname{Supp}(\rho) \, .
	\end{equation}

We consider travelling fronts corresponding to an invading cell population whereby the core of the population, where we expect the prevailing cell phenotype to be the most proliferative phenotype $y=0$, is located at $z=-\infty$. Hence, we complement the differential equation~\eqref{transport_equation_bar_y} with the following boundary condition
				\begin{equation}	
			\label{transport_equation_bar_yBCs}
			\bar{y}(-\infty) = 0 \, ,
					\end{equation}
and this, along with the expression~\eqref{rhogen} of $\rho(z)$, formally gives, under assumptions~\eqref{ass:ry},
$$
\rho(-\infty) =  r(0) > 0 \, .
$$
					
\subsubsection{Minimal wave speed and monotonicity of $\bar{y}(z)$} 
Recalling that $\partial_{yy}^2 u(z, \bar{y}(z)) < 0$, under assumptions~\eqref{ass:alphay} and~\eqref{ass:ry}, the non-local differential equation~\eqref{transport_equation_bar_y} for $\bar{y}(z)$ subject to the the boundary condition~\eqref{transport_equation_bar_yBCs} is such that if 
\begin{equation}\label{c_min}
    c >  \Big|\inf_{z \in \operatorname{Supp}(r(\bar{y}))} \alpha(\bar{y}(z)) \, v_R(\rho)  \Big| =: c_{\rm min}
\end{equation}
then $\bar{y}'(z)>0$ on $\operatorname{Supp}(\rho)$, and thus the locally prevailing cell phenotype $\bar{y}(z)$ will grow monotonically from $0$ to $1$ moving from the rear to the leading edge of the invading front. Biologically, this means that proliferative cells constitute the core of the population at the back of the front, while more mobile cells occupy the leading edge of the front. 

Note that the fact that $\bar{y}(z)$ is monotone on $\operatorname{Supp}(\rho)$, connecting $0$ to $1$, along with the expression~\eqref{rhogen} of $\rho(z)$ and the assumption $r(1)=0$ (see assumptions~\eqref{ass:ry}) imply that the position of the leading edge of the travelling front $\rho(z)$ coincides with the unique point $\ell > -\infty$ such that $\bar{y}(\ell)=1$ and $\bar{y}(z)<1$ on $(-\infty,\ell)$.

\subsection{Numerical verification of the results of the formal analysis}

\begin{figure}
\includegraphics[width=\textwidth]{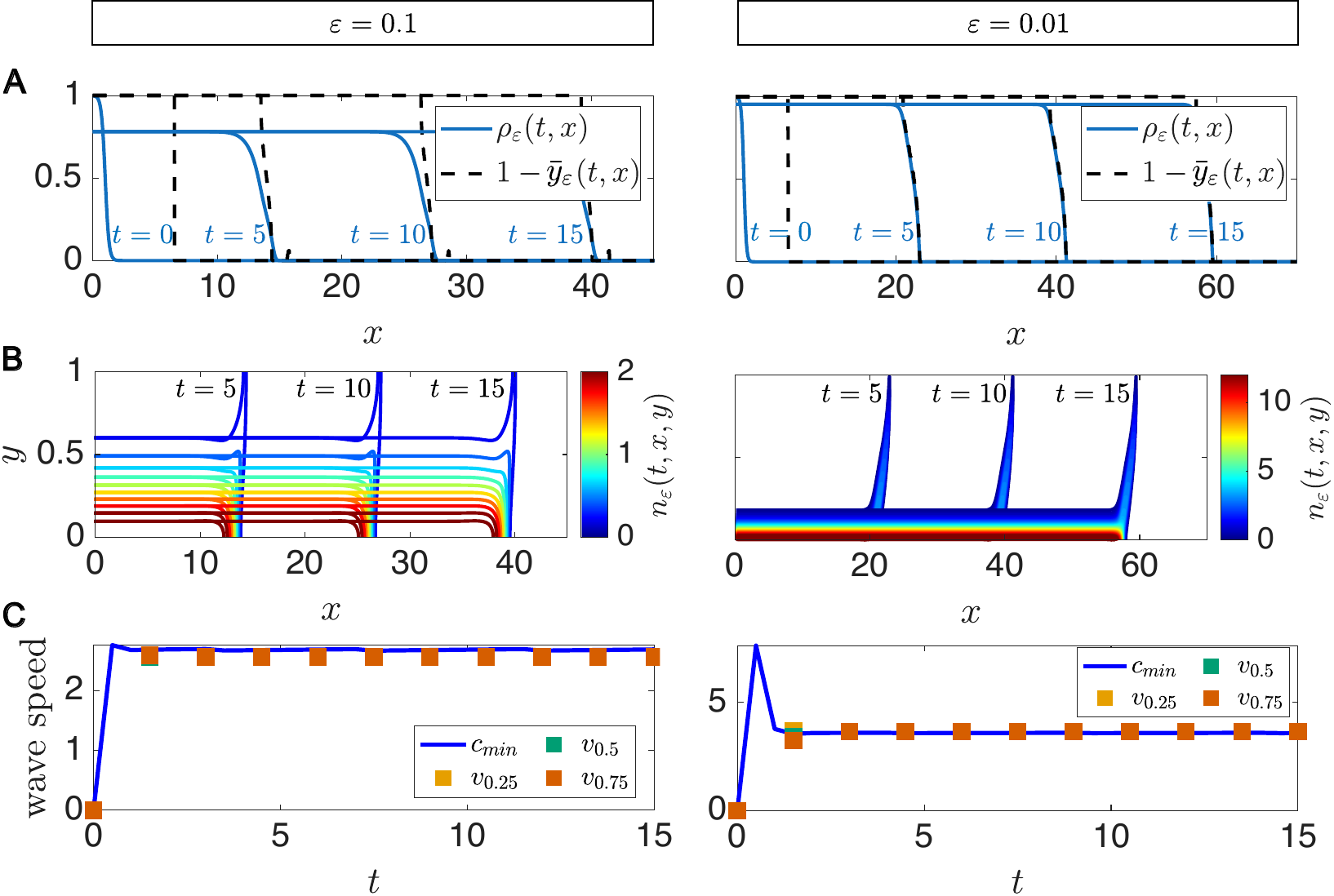}
\caption{Numerical solutions of the rescaled non-local PDE~\eqref{eq:modeleps} complemented by~\eqref{def:VR1}, \eqref{ass:G}, \eqref{ass:alphay}, \eqref{ass:ry}, and~\eqref{def:alpharhat}, with $R = 1$, $r_0=1$, and $\alpha_0 = 20$, for 
$\varepsilon = 0.1$ (left panels) and $\varepsilon = 0.01$ (right panels).
(A) Comparison between $r(\bar{y}_\varepsilon(t,x)) = 1 - \bar{y}_\varepsilon(t,x)$ with $\bar{y}_\varepsilon(t,x)$ computed via~\eqref{def:numdomphen} (black dashed lines) and $\rho_{\varepsilon}(t,x)$ (blue solid lines) at times $t \in \{0, 5, 10, 15\}$. (B) Level lines of $n_\varepsilon(t,x,y)$ at times $t \in \{5, 10, 15\}$.
(C) Comparison between the numerical wave speed $v_{S_i}(t)$, which is obtained by tracking the level sets $\rho_\varepsilon(t,x) = S_i$ for $S_i \in \{0.25, 0.5, 0.75\}$, and the minimum wave speed $c_{\min}$, which is computed numerically through the formula provided by~\eqref{c_min}. All simulations are performed taking $x \in [0,L]$, with $L = 100$, under zero-flux boundary conditions and the initial condition $n(0,x,y) \equiv n_0(x) := \tfrac12\!\left(1-\tanh\!\left(\frac{x-1}{0.3}\right)\right)$.} \label{fig_alpha20_eps01_eps001}
\end{figure}

To test the predictions of the formal analysis, we perform refined numerical simulations of the rescaled non-local PDE~\eqref{eq:modeleps} complemented by definitions~\eqref{def:VR1} and \eqref{ass:G}, under assumptions~\eqref{ass:alphay} and~\eqref{ass:ry}. The results of these simulations are reported in 
Figure~\ref{fig_alpha20_eps01_eps001} for 
$\varepsilon = 0.1$ and $\varepsilon = 0.01$, respectively. 

Reinforcing our earlier findings and consistent with the formal analysis, we observe the emergence of a phenotype-structured travelling wave profile for the (total) cell density (see Figure~\ref{fig_alpha20_eps01_eps001}A), in which the prevailing cell phenotype, i.e. the phenotype $\bar{y}_{\varepsilon}(t,x)$ such that
\begin{equation}
\label{def:numdomphen}
n_\varepsilon(t,x,\bar{y}_{\varepsilon}(t,x)) = \max_{y \in [0,1]} n_\varepsilon(t,x,y)\, , \quad x \in {\rm Supp}(\rho_\varepsilon) \, ,
\end{equation}
is spatially structured (see Figure~\ref{fig_alpha20_eps01_eps001}B). Specifically, the prevailing cell phenotype monotonically increases from values closer to $0$ (corresponding to higher proliferation/lower mobility) in the wave rear, to values closer to $1$ (corresponding to lower proliferation/higher mobility) at the wave front. Notably, as $\varepsilon$ is decreased, we observe the expected convergence of numerical solutions: $\rho_\varepsilon(t,x)$ converges to the expression of $\rho(z)$ provided by~\eqref{rhogen} (see Figure~\ref{fig_alpha20_eps01_eps001}A), and the wave speed estimated from numerical simulations converges to the predicted analytical minimum wave speed, computed numerically through the formula provided by~\eqref{c_min} (see Figure~\ref{fig_alpha20_eps01_eps001}C).

\section{Phenotypic heterogeneity in the signaller-receiver interaction}

Above we have assumed that the signalling cells are indistinguishable for the receiver, which permitted a reduction in the model complexity. However, it is plausible that responses will depend on the phenotype of both the signaller and receiver, necessitating the general form~\eqref{eq:nadpsede1} with some appropriate form for $k_R$. To illustrate the wider flexibility of the framework, we consider a brief extension of the formal analysis to cover such cases. 
	
Under the same scaling as that underlying the rescaled non-local PDE model~\eqref{eq:modeleps}, the non-local PDE model~\eqref{eq:nadpsede1} reads as
\beq
\label{eq:modelfulleps}
\begin{cases}
\e \, \partial_t n_{\e} - \e \, \partial_x \left(n_{\e} \, v_R[n_{\e}](y) \right) = G(\rho_{\e},y) n_{\e} + \e^2 \, \partial^2_{xx} n_{\e} +\e^2 \, \partial^2_{yy} n_{\e} \, , \quad (x,y) \in \mathbb{R} \times(0,1)
\\\\
\displaystyle{\rho_{\e}(t,x) := \int_0^1 n_{\e}(t,x,y) \, {\rm d}y \, ,}
\end{cases}
\eeq
with
\beq
\label{def:VR1full}
v_R[n_\e](y) := \int_{-R}^{R} \int_{0}^1  k_R(s,y,q)n_\e(t,x+s,q)\, {\rm d}q \, {\rm d}s.
\eeq
In the case where
\beq
\label{def:kRfull}
k_R(s,y,q) := \alpha(y) \,  \frac{1}{2R} \mbox{sgn} (s) \, \kappa(y,q)
\eeq
with $\alpha(y)$ satisfying assumptions~\eqref{ass:alphay} and with $\kappa(y,q)$ such that
\beq
\label{ass:kappa}
\kappa(y,q) > 0 \, ,
\eeq
calculations analogous to those carried out in Section~\ref{sec:formalanalysis} allow one to show that, in the asymptotic regime $\e \to 0$, the rescaled non-local PDE model~\eqref{eq:modelfulleps}, complemented by definitions~\eqref{ass:G} and~\eqref{def:VR1full}, under assumptions~\eqref{ass:alphay}, \eqref{ass:ry}, \eqref{def:kRfull}, and~\eqref{ass:kappa}, formally admits travelling wave solutions which exhibit concentration phenomena of type~\eqref{eq:convtodirac}, where $\rho(z)$ is given by~\eqref{rhogen} and $\bar{y}(z)$ satisfies the following non-local differential equation
\begin{equation} \label{transport_equation_bar_yfull}
\begin{cases}
\left[c + \alpha(\bar{y}(z)) \, V_R[\rho,\bar{y}](\bar{y}(z))  \right] \,\bar{y}'(z)  = \dfrac{1}{\partial_{yy}^2 u(z, \bar{y}(z))} \, \dfrac{{\rm d} r}{{\rm d}y}(\bar{y}(z)) \, ,  
\\\\
\rho(z)=r\left(\bar{y}(z)\right) \, ,
\end{cases}
z \in \operatorname{Supp}(\rho) \, ,
\end{equation}
with
$$
V_R[\rho,\bar{y}](y) = \frac{1}{2R} \int_{-R}^{R} \mbox{sgn} (s) \, \kappa(y,\bar{y}(z+s))\rho(z+s) \, {\rm d}s \, .
$$
These solutions are such that if 
\begin{equation}\label{c_minfull}
c >  \Big|\inf_{z \in \operatorname{Supp}(r(\bar{y}))} \alpha(\bar{y}(z)) \, V_R[\rho,\bar{y}](\bar{y}(z)) \Big| =: c_{\rm min}
\end{equation}
then $\bar{y}'(z)>0$ on $\operatorname{Supp}(\rho)$. 
	
To illustrate this within a specific example, consider now~\eqref{eq:modelfulleps} complemented by~\eqref{ass:G}, \eqref{ass:alphay}, \eqref{ass:ry}, \eqref{def:alpharhat}, \eqref{def:VR1full}, and \eqref{def:kRfull}, along with the following definition
\beq\label{eq:kappayz}
\kappa(y,q) := \frac{\exp^{-(y-q)^2/2 \sigma^2}}{\displaystyle{\int_0^1 \exp^{-(y-q)^2/2 \sigma^2} \, {\rm d}q}},
\eeq
which satisfies assumption~\eqref{ass:kappa} and is also such that $\int_0^1 \kappa(y,q) \, {\rm d}q = 1$ for all $y \in [0,1]$. Definition~\eqref{eq:kappayz} expresses the idea that the strength of repulsive interactions experienced by a cell not only depends on the cell's phenotypic state, but also on the phenotypic similarity between the cell and the signalling cells. Specifically, stronger interactions occur between cells that express similar phenotypes and, in particular, under assumptions~\eqref{ass:alphay}, \eqref{def:kRfull}, and~\eqref{ass:kappa}, the strongest interactions are those between a cell that has a high degree of contact-induced dispersal (i.e. it expresses a phenotype corresponding to a high value of $y$) and interacts with other cells of high degree of contact-induced dispersal. The parameter $\sigma$ is a concentrating parameter for this dependence on phenotypic similarity. Specifically, as $\sigma \rightarrow \infty$ we recover the earlier model (no dependence on phenotypic similarity), while as $\sigma \rightarrow 0$ interactions will only occur when the cells have an identical phenotype, which makes the advection term in~\eqref{eq:modelfulleps} local in phenotype.

\begin{figure}
\includegraphics[width=\textwidth]{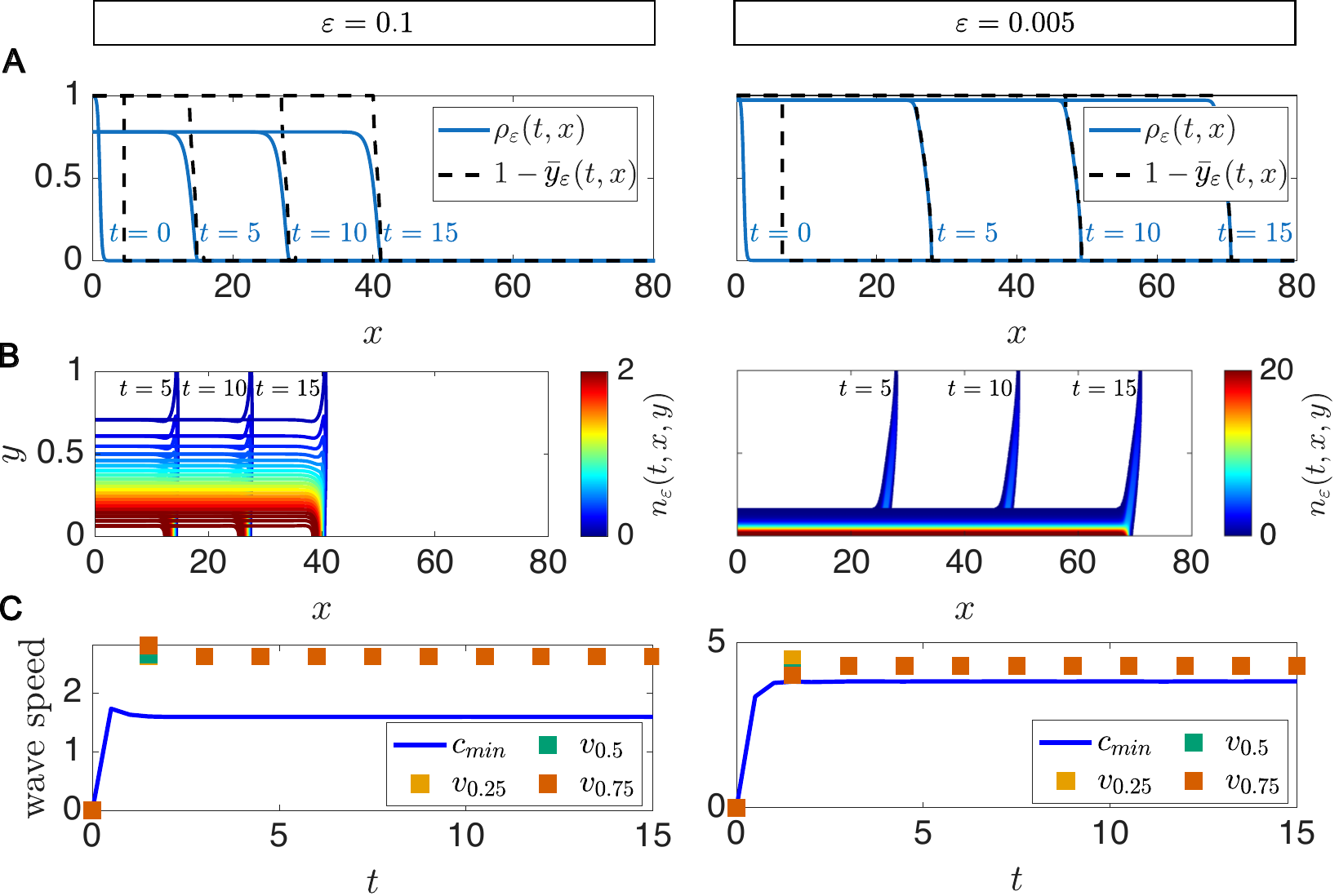}
\caption{Numerical solutions of the rescaled non-local PDE~\eqref{eq:modelfulleps} complemented by~\eqref{ass:G}, \eqref{ass:alphay}, \eqref{ass:ry}, \eqref{def:alpharhat}, \eqref{def:VR1full}, \eqref{def:kRfull}, and \eqref{eq:kappayz}, with $R = 1$, $r_0=1$, $\alpha_0 = 20$, and $\sigma=0.5$ for $\varepsilon = 0.1$ (left panels) and $\varepsilon = 0.005$ (right panels). (A) Comparison between $r(\bar{y}_\varepsilon(t,x)) = 1 - \bar{y}_\varepsilon(t,x)$ with $\bar{y}_\varepsilon(t,x)$ computed via~\eqref{def:numdomphen} (black dashed lines) and $\rho_{\varepsilon}(t,x)$ (blue solid lines) at times $t \in \{0, 5, 10, 15\}$. (B) Level lines of $n_\varepsilon(t,x,y)$ at times $t \in \{5, 10, 15\}$.
(C) Comparison between the numerical wave speed $v_{S_i}(t)$, which is obtained by tracking the level sets $\rho_\varepsilon(t,x) = S_i$ for $S_i \in \{0.25, 0.5, 0.75\}$, and the minimum wave speed $c_{\min}$, which is computed numerically through the formula provided by~\eqref{c_minfull}. All simulations are performed taking $x \in [0,L]$, with $L = 100$, under zero-flux boundary conditions and the initial condition $n(0,x,y) \equiv n_0(x) := \tfrac12\!\left(1-\tanh\!\left(\frac{x-1}{0.3}\right)\right)$.} \label{fig_alpha20_eps01}
\end{figure}

\begin{figure}
\includegraphics[width=\textwidth]{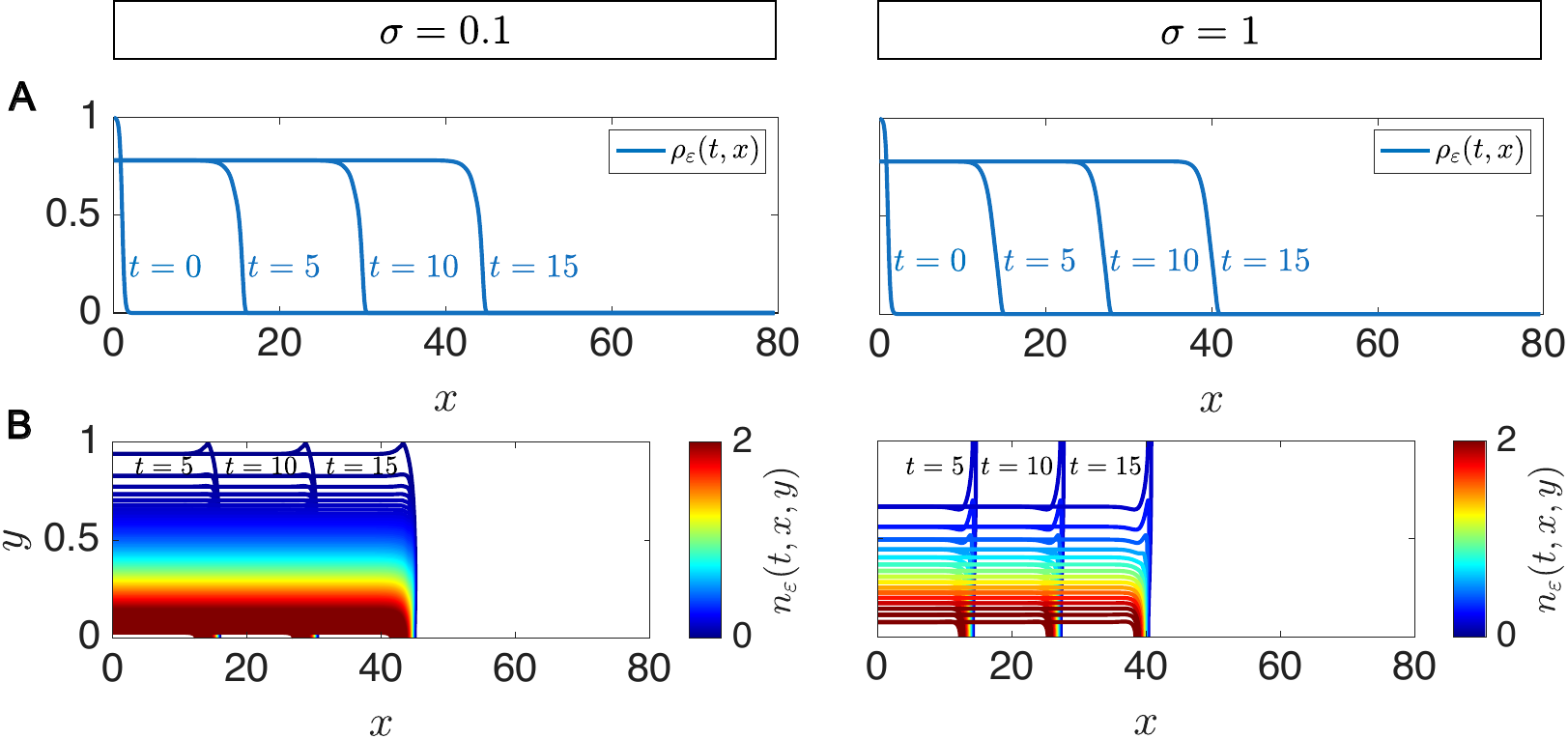}
\caption{Numerical solutions of the rescaled non-local PDE~\eqref{eq:modelfulleps} complemented by~\eqref{ass:G}, \eqref{ass:alphay}, \eqref{ass:ry}, \eqref{def:alpharhat}, \eqref{def:VR1full}, \eqref{def:kRfull}, and \eqref{eq:kappayz}, with $R = 1$, $r_0=1$, $\alpha_0 = 20$, and $\varepsilon=0.1$, for $\sigma = 0.1$ (left panels) and $\sigma = 1$ (right panels). (A) Spatial profiles of $\rho_{\varepsilon}(t,x)$ (blue solid lines) at times $t \in \{0, 5, 10, 15\}$. (B) Level lines of $n_\varepsilon(t,x,y)$ at times $t \in \{5, 10, 15\}$. All simulations are performed taking $x \in [0,L]$, with $L = 100$, under zero-flux boundary conditions and the initial condition $n(0,x,y) \equiv n_0(x) := \tfrac12\!\left(1-\tanh\!\left(\frac{x-1}{0.3}\right)\right)$.}
\label{fig_alpha20_eps01_sigma}
\end{figure}

As indicated by Figure~\ref{fig_alpha20_eps01}, and corroborating the analytical findings, the model generates qualitatively similar behaviour under this extension. Specifically, we observe the formation of waves with a phenotype structuring from the rear to front of the wave. The degree of this structuring varies with the concentration parameter, where for smaller $\sigma$ we observe a less pronounced structuring, see Figure~\ref{fig_alpha20_eps01_sigma}. Intuitively, as $\sigma$ decreases towards zero, the cells will interact with an increasingly small proportion of the population and, as such, we may expect the structuring to become less prominent. As a final note, we remark that the quantitative agreement with the analytical predictions for the wave speed is reduced in the extended model, if using similar resolution for the numerical scheme. The discrepancy reduces as the numerical discretisation is refined, though at the cost of significant simulation time. As such, while using the full doubly non-local framework can allow additional nuance to be incorporated within the responses, it can place further numerical demands in order to accurately capture the dynamics -- we discuss this further below. 
    
\section{Discussion}

In this paper, we have extended a non-local advection-diffusion model for the movement of biological populations to include continuous phenotypic variability across the population. Consequently, the resulting model comprises two distinct forms of non-locality: a non-local advection term, that accounts for how interactions between nearby individuals influence movement, and the non-locality that integrates phenotypic variability across the population. The double integration within the advection velocity -- integration across each of physical and phenotype space -- has been found in derivations of similar models by other authors~\cite{buttenschon2018space,jewell2026phenotype}. 

This general formulation can be adapted to describe numerous phenomena. The caveat, of course, is a model complexity that resists detailed study; for example, the double integration incurs a significant numerical cost when simulating the model equations and analytical exploration of non-local PDE models of biological movement remains relatively undeveloped in comparison to their local counterparts. To allow further progress, we therefore reduced to a simpler form that eliminates the double integration but retains the distinct non-localities. Within this simpler setting, we considered the test case of an expanding cell population, relevant to applications that range from embryonic development to cancer growth. Specifically, we considered a population of cells that proliferate and disperse by CIL, where the collision between two cells leads to their mutual repulsion~\cite{abercrombie1970contact,carmona2008contact}. Both the proliferation rate and the strength of repulsion-induced dispersal were assumed to depend on the phenotype of the cells. For certain parameter regimes, the faster rate of invasion under high CIL could be accompanied by a spatially-structured travelling wave profile: different phenotypes dominating distinct positions of the wave. Specifically, for the trade-off scenario in which fast dispersing cells have slow proliferation (and vice versa), this structuring consists of fast dispersing and slow proliferating cells at the front, and slow dispersing and fast proliferating cells at the rear. By exploiting the parameter setting in which this structuring was observed, we were able to formally characterise analytically the travelling wave profile. These findings echo similar findings for related models that rely on purely local advection terms, such as in the context of pressure-based movement~\cite{Lorenzi:2021,macfarlane2022individual} or chemotaxis and haptotaxis movement \cite{freingruber2025trait,Lorenzi:2024,Lorenzi:2022}. Consequently, one implication of our findings is that the mathematical techniques underlying the formal method previously applied to models with local advection can also be used for the more challenging scenario of non-local advection, underscoring the robustness of the method.

A brief study indicated that these results extend to scenarios in which the full double integral structure is retained. While a limiting factor of such models lies in their heavy computational cost, they do allow additional biological details to be incorporated. For CIL-based repulsion, the transient formation of adhesion complexes (such as Cadherins or Eph-Ephrins) between colliding cells activates intracellular pathways that ultimately lead to a reversal of moment direction \cite{roycroft2016molecular}. Naturally, interactions are more likely to occur if both of the cells are expressing high levels of the relevant cell surface receptor molecules, which could in turn be a manifestation of their phenotypic state. Modelling such detail would form a natural next step.
	
The structuring of cellular waves into one in which distinct subtypes occupy different positions of the wave has received much recent attention, for example, in the context of certain neural crest populations \cite{mclennan2015neural}, wound healing \cite{vishwakarma2018mechanical}, and cancer invasion \cite{vilchez2021decoding}. Such studies have often been phrased in terms of leaders and followers, where the leaders are those that occupy positions at the front of the wave and (often) are characterised by a strong migratory response. Given that models in which the movement mechanism is based on pressure~\cite{Lorenzi:2021,macfarlane2022individual} or chemotaxis/haptotaxis~\cite{freingruber2025trait,Lorenzi:2024,Lorenzi:2022} give rise to a similar structuring, the results here reinforce the idea that this structuring is a natural consequence of a trade-off between the ability to move and ability to proliferate: it forms robustly and independently of the precise mechanism that drives movement. 

A number of further explorations would be of interest. On the analytical side we note that the travelling wave analysis relies on a particular parameter regime or scaling of the model. Numerical simulations, however, suggest that travelling wave solutions are a general feature of the model, forming outside this scaling, although not necessarily with the same degree of phenotype structuring. Consequently, investigating travelling wave solutions within other biologically relevant parameter regimes would be of significant interest.

From a numerical perspective, the models considered in this work pose several challenges, particularly in the regime of small $\varepsilon$. Here, the reduced regularising effect of diffusion, the emergence of sharp spatial wavefronts, and the occurrence of concentration in the phenotypic dimension demand an increasingly refined discretisation. As one approaches the asymptotic regime by decreasing $\varepsilon$, we observed that spatial grid refinement is particularly crucial, in that decreasing $\varepsilon$ without a corresponding reduction in the resolution of the spatial grid can lead to a larger discrepancy between the numerically estimated wave speed and the analytically predicted wave speed; this discrepancy can be decreased by simultaneously refining the spatial grid. These difficulties are particularly pronounced when non-local interactions depend on both the spatial and phenotypic distributions: the numerical approximation of the additional integral introduces a further source of error that may propagate into the approximation of the non-local advective velocity. Consequently, the development of asymptotic-preserving numerical schemes, together with adaptive discretisation strategies, constitutes an interesting direction for future research.

On the modelling side, we note that we have focussed purely on repulsion between cells: an interaction between two cells leads to their movement away from each other, and hence acts to enhance their dispersal. Non-local advection-diffusion models have also been extensively used to describe dynamics due to attracting interactions, particularly those that result from cell-to-cell adhesion. Classic experiments have shown that heterogeneous mixtures of cells can spatially reorganise into distinct arrangements~\cite{townes1955directed}, a process of cell sorting that has been proposed to result from differential adhesion for the different populations in the mixture~\cite{steinberg2007differential}. Non-local advection-diffusion models have proven successful at replicating cell sorting dynamics, where formulations have concentrated on the coupling of two~\cite{armstrong2006continuum,carrillo2019population,falco2025nonlocal,murakawa2015continuous,painter2015nonlocal,painter2024variations} or even three~\cite{gerisch2010mathematical} non-local advection-diffusion models, respectively to describe mixtures of two or three distinct cell populations each with its particular set of adhesion characteristics. 

The expression of adhesion molecules can be highly variable across some population~\cite{bosco2007differential}. As such, given that a cell's adhesiveness will be partly a function of its expression of adhesion molecules, cell mixtures are perhaps less a composition of two or three discrete states and more a mixture of cells that span some quasi-continuous spectrum of adhesiveness. Understanding the possible sorting across continuously structured adhesive populations would be a point for further investigation. Obviously, investigating such behaviour would also mean an analytical shift away from the objects of study considered here (i.e. travelling waves), and towards studies into pattern formation. On this we note some interesting developments using a closely related framework~\cite{jewell2026phenotype}.

In a similar fashion, it would be of interest to extend to a population that ranges from a tendency to adhere (i.e. attracting interactions) to a tendency to disperse (i.e. repelling interactions). Such a spectrum echoes populations in which some of the cells are undergoing epithelial to mesenchymal transition (EMT), whereby cells downregulate their adhesivity (and epithelial characteristics) and become increasingly migratory (i.e. more mesenchymal). EMT has been associated  in the context of both physiological (e.g. embryonic development~\cite{nakaya2013emt} and wound healing~\cite{haensel2018epithelial}) and pathological scenarios (e.g. cancer invasion~\cite{brabletz2018emt}).   

Simplistically, we have concentrated on a scenario in which phenotype switching is random, modelled as a classical Fickian diffusion process along the phenotype dimension. In many processes, however, phenotype switching will be non-random -- e.g. cells that alter phenotype as they mature, or cells that change phenotype according to specific environmental factors. For example, in the context of chick cranial neural crest invasion, whether a cell profiles as a leader or follower type depends on its exposure to environmental factors such as VEGF~\cite{mclennan2015vegf}. Consequently, extending the study to include some form of environmentally-directed phenotypic transitioning would allow the framework to be applied to other biological problems.

While the modelling here has been motivated in the context of cellular populations, it is by no means restricted to such problems. Non-local advection-diffusion models have had wide application in an ecological context~\cite{wang2023open,painter2024biological}, namely to describe grouping or segregation between animals. Naturally, phenotype variability will be considerable across the members of some species, which could, for example, manifest in different movement responses according to the behaviour of others. As such, moving to a continuously-structured framework would provide a natural approach to account for and examine the impact of such population heterogeneity. 

Taken together, the results of this initial study along with the underlying modelling methods and mathematical techniques point the way towards novel compelling research directions for the development, study, and application of phenotype-structured non-local advection-diffusion models of biological movement.

\backmatter

\bmhead{Acknowledgements} 
{All authors are members of GNFM (Gruppo
Nazionale per la Fisica Matematica) of INdAM (Istituto Nazionale
di Alta Matematica), Italy.}

\begin{itemize}
\item Funding: {VG and SB acknowledge support from the London Mathematical Society through a Research in Pairs grant (ref. 42411).}
\item Conflict of interest/Competing interests: Not applicable
\item Ethics approval and consent to participate: Not applicable
\item Consent for publication: All authors granted consent for publication
\item Data availability: Not applicable 
\item Materials availability: Not applicable
\item Code availability: \url{https://github.com/MathGiu/PS_non-local_AD}
\end{itemize}



\bibliography{refs}

@article{potts2019spatial,
  title={Spatial Memory and Taxis-Driven Pattern Formation in Model Ecosystems: JR Potts, MA Lewis},
  author={Potts, Jonathan R and Lewis, Mark A},
  journal={Bulletin of mathematical biology},
  volume={81},
  number={7},
  pages={2725--2747},
  year={2019},
  publisher={Springer}
}

@article{giunta2022detecting,
  title={Detecting minimum energy states and multi-stability in nonlocal advection--diffusion models for interacting species: V. Giunta et al.},
  author={Giunta, Valeria and Hillen, Thomas and Lewis, Mark A and Potts, Jonathan R},
  journal={Journal of Mathematical Biology},
  volume={85},
  number={5},
  pages={56},
  year={2022},
  publisher={Springer}
}

@article{giunta2025phylogeny,
  title={A phylogeny of biological patterns formed by nonlocal advection},
  author={Giunta, Valeria and Hillen, Thomas and Lewis, Mark A and Potts, Jonathan R},
  journal={arXiv preprint arXiv:2506.00489},
  year={2025}
}

@article{freingruber2025trait,
	author = {Freingruber, Viktoria and Lorenzi, Tommaso and Painter, Kevin J and Ptashnyk, Mariya},
	journal = {Nonlinearity},
	number = {10},
	pages = {105006},
	publisher = {IOP Publishing},
	title = {Trait-structured chemotaxis: exploring ligand-receptor dynamics and travelling wave properties in a {K}eller--{S}egel model},
	volume = {38},
	year = {2025}}

@article{perthame2008dirac,
	author = {Perthame, Beno{\^\i}t and Barles, Guy},
	journal = {Indiana University Mathematics Journal},
	pages = {3275--3301},
	publisher = {JSTOR},
	title = {Dirac concentrations in {L}otka-{V}olterra parabolic {PDE}s},
	year = {2008}}

@article{lorz2011dirac,
	author = {Lorz, Alexander and Mirrahimi, Sepideh and Perthame, Beno{\^\i}t},
	journal = {Communications in Partial Differential Equations},
	number = {6},
	pages = {1071--1098},
	publisher = {Taylor \& Francis},
	title = {Dirac mass dynamics in multidimensional nonlocal parabolic equations},
	volume = {36},
	year = {2011}}

@article{Diekmann:2005,
	author = {Diekmann, Odo and Jabin, Pierre-Emanuel and Mischler, St{\'e}phane and Perthame, Benoit},
	doi = {10.1016/j.tpb.2004.12.003},
	journal = {Theoretical Population Biology},
	number = {4},
	pages = {257-271},
	title = {The dynamics of adaptation: {A}n illuminating example and a {H}amilton--{J}acobi approach},
	volume = {67},
	year = {2005}}

@article{barles2009concentration,
	author = {Barles, Guy and Mirrahimi, Sepideh and Perthame, Beno{\^\i}t},
	journal = {Methods and Applications of Analysis},
	number = {3},
	pages = {321--340},
	title = {Concentration in {L}otka-{V}olterra parabolic or integral equations: a general convergence result},
	volume = {16},
	year = {2009}}

@article{carmona2008contact,
	author = {Carmona-Fontaine, Carlos and Matthews, Helen K and Kuriyama, Sei and Moreno, Mauricio and Dunn, Graham A and Parsons, Maddy and Stern, Claudio D and Mayor, Roberto},
	journal = {Nature},
	number = {7224},
	pages = {957--961},
	publisher = {Nature Publishing Group UK London},
	title = {Contact inhibition of locomotion in vivo controls neural crest directional migration},
	volume = {456},
	year = {2008}}

@article{painter2024biological,
	author = {Painter, Kevin J and Hillen, Thomas and Potts, Jonathan R},
	journal = {Mathematical Models and Methods in Applied Sciences},
	number = {01},
	pages = {57--107},
	publisher = {World Scientific},
	title = {Biological modeling with nonlocal advection--diffusion equations},
	volume = {34},
	year = {2024}}

@article{Lorenzi:2021,
	author = {Lorenzi, Tommaso and Perthame, Benoit and Ruan, Xinran},
	doi = {10.1017/S0956792521000218},
	journal = {European Journal of Applied Mathematics},
	month = {07},
	pages = {1-18},
	title = {Invasion fronts and adaptive dynamics in a model for the growth of cell populations with heterogeneous mobility},
	volume = {33},
	year = {2021}}

@article{Lorenzi:2022,
	author = {Lorenzi, Tommaso and Painter, Kevin J.},
	doi = {10.1016/j.ijnonlinmec.2021.103885},
	journal = {International Journal of Non-Linear Mechanics},
	title = {Trade-offs between chemotaxis and proliferation shape the phenotypic structuring of invading waves},
	year = {2022}}

@article{Lorenzi:2024,
	author = {Lorenzi, Tommaso and Macfarlane, Fiona R and Painter, Kevin J},
	doi = {10.1017/S0956792524000056},
	journal = {European Journal of Applied Mathematics},
	pages = {1--33},
	publisher = {Cambridge University Press},
	title = {Derivation and travelling wave analysis of phenotype-structured haptotaxis models of cancer invasion},
	year = {2024}}

@article{Barles:1990,
	author = {Barles, Guy and Evans, Lawrence C and Souganidis, Panagiotis E},
	doi = {10.1215/S0012-7094-90-06132-0},
	journal = {Duke Mathematical Journal},
	title = {Wavefront propagation for reaction-diffusion systems of {PDE}},
	volume = {61},
	year = {1990}}

@article{Evans:1989,
	author = {Evans, Lawrence and Souganidis, Panagiotis},
	journal = {Indiana University Mathematics Journal},
	number = {1},
	pages = {141-172},
	publisher = {Indiana University Mathematics Department},
	title = {A {PDE} approach to geometric optics for certain semilinear parabolic equations},
	volume = {38},
	year = {1989}}

@article{Fleming:1986,
	author = {Fleming, Wendell H. and Souganidis, Panagiotis},
	journal = {Annali Della Scuola Normale Superiore Di Pisa-classe Di Scienze},
	pages = {171-192},
	title = {{PDE}-viscosity solution approach to some problems of large deviations},
	volume = {13},
	year = {1986}}

@article{Lorenzi:2025,
	author = {Lorenzi, Tommaso and Painter, Kevin J and Villa, Chiara},
	doi = {10.1007/s00285-025-02223-y},
	journal = {Journal of Mathematical Biology},
	number = {6},
	pages = {61},
	publisher = {Springer},
	title = {Phenotype structuring in collective cell migration: a tutorial of mathematical models and methods},
	volume = {90},
	year = {2025}}

@article{weissenbruch2025neural,
	author = {Wei{\ss}enbruch, Kai and Mayor, Roberto},
	journal = {Annual Review of Cell and Developmental Biology},
	number = {1},
	pages = {159--185},
	publisher = {Annual Reviews},
	title = {Neural Crest Migration Orchestrated by Molecular and Mechanical Signals},
	volume = {41},
	year = {2025}}

@article{mclennan2015neural,
	author = {McLennan, Rebecca and Schumacher, Linus J and Morrison, Jason A and Teddy, Jessica M and Ridenour, Dennis A and Box, Andrew C and Semerad, Craig L and Li, Hua and McDowell, William and Kay, David and others},
	journal = {Development},
	number = {11},
	pages = {2014--2025},
	publisher = {The Company of Biologists},
	title = {Neural crest migration is driven by a few trailblazer cells with a unique molecular signature narrowly confined to the invasive front},
	volume = {142},
	year = {2015}}

@article{vishwakarma2018mechanical,
	author = {Vishwakarma, Medhavi and Di Russo, Jacopo and Probst, Dimitri and Schwarz, Ulrich S and Das, Tamal and Spatz, Joachim P},
	journal = {Nature communications},
	number = {1},
	pages = {3469},
	publisher = {Nature Publishing Group UK London},
	title = {Mechanical interactions among followers determine the emergence of leaders in migrating epithelial cell collectives},
	volume = {9},
	year = {2018}}

@article{mayor2016front,
	author = {Mayor, Roberto and Etienne-Manneville, Sandrine},
	journal = {Nature Reviews Molecular Cell Biology},
	number = {2},
	pages = {97--109},
	publisher = {Nature Publishing Group UK London},
	title = {The front and rear of collective cell migration},
	volume = {17},
	year = {2016}}

@article{alert2020physical,
	author = {Alert, Ricard and Trepat, Xavier},
	journal = {Annual Review of Condensed Matter Physics},
	number = {1},
	pages = {77--101},
	publisher = {Annual Reviews},
	title = {Physical models of collective cell migration},
	volume = {11},
	year = {2020}}

@article{cheung2025collective,
	author = {Cheung, Kevin J and Horne-Badovinac, Sally},
	journal = {Nature Reviews Molecular Cell Biology},
	number = {10},
	pages = {741--758},
	publisher = {Nature Publishing Group UK London},
	title = {Collective cell migration modes in development, tissue repair and cancer},
	volume = {26},
	year = {2025}}

@article{buttenschon2020bridging,
	author = {Buttensch{\"o}n, Andreas and Edelstein-Keshet, Leah},
	journal = {PLoS Computational Biology},
	number = {12},
	pages = {e1008411},
	publisher = {Public Library of Science San Francisco, CA USA},
	title = {Bridging from single to collective cell migration: A review of models and links to experiments},
	volume = {16},
	year = {2020}}

@article{janiszewska2020cell,
	author = {Janiszewska, Michalina and Primi, Marina Candido and Izard, Tina},
	journal = {Journal of Biological Chemistry},
	number = {8},
	pages = {2495--2505},
	publisher = {Elsevier},
	title = {Cell adhesion in cancer: Beyond the migration of single cells},
	volume = {295},
	year = {2020}}

@article{vilchez2021decoding,
	author = {Vilchez Mercedes, Samuel A and Bocci, Federico and Levine, Herbert and Onuchic, Jos{\'e} N and Jolly, Mohit Kumar and Wong, Pak Kin},
	journal = {Nature Reviews Cancer},
	number = {9},
	pages = {592--604},
	publisher = {Nature Publishing Group UK London},
	title = {Decoding leader cells in collective cancer invasion},
	volume = {21},
	year = {2021}}

@article{armstrong2006continuum,
	author = {Armstrong, Nicola J and Painter, Kevin J and Sherratt, Jonathan A},
	journal = {Journal of Theoretical Biology},
	number = {1},
	pages = {98--113},
	publisher = {Elsevier},
	title = {A continuum approach to modelling cell--cell adhesion},
	volume = {243},
	year = {2006}}

@article{carrillo2019population,
	author = {Carrillo, Jose A and Murakawa, Hideki and Sato, Makoto and Togashi, Hideru and Trush, Olena},
	journal = {Journal of Theoretical Biology},
	pages = {14--24},
	publisher = {Elsevier},
	title = {A population dynamics model of cell-cell adhesion incorporating population pressure and density saturation},
	volume = {474},
	year = {2019}}

@article{murakawa2015continuous,
	author = {Murakawa, Hideki and Togashi, Hideru},
	journal = {Journal of Theoretical Biology},
	pages = {1--12},
	publisher = {Elsevier},
	title = {Continuous models for cell--cell adhesion},
	volume = {374},
	year = {2015}}

@article{gerisch2010mathematical,
	author = {Gerisch, Alf and Painter, Kevin J},
	journal = {Cell mechanics: from single scale-based models to multiscale modeling},
	pages = {319--350},
	publisher = {CRC Press Boca Raton, FL},
	title = {Mathematical modelling of cell adhesion and its applications to developmental biology and cancer invasion},
	volume = {2},
	year = {2010}}

@article{keegstra2022ecological,
	author = {Keegstra, Johannes M and Carrara, Francesco and Stocker, Roman},
	journal = {Nature Reviews Microbiology},
	number = {8},
	pages = {491--504},
	publisher = {Nature Publishing Group UK London},
	title = {The ecological roles of bacterial chemotaxis},
	volume = {20},
	year = {2022}}

@article{verhulst1838,
	author = {Verhulst, P-F.},
	journal = {Corresp. Math. Phys},
	pages = {113---121},
	title = {Notice sur la loi que la population poursuit dans son accroissement},
	volume = {10},
	year = {1838}}

@article{falco2025nonlocal,
	author = {Falc{\'o}, Carles and Baker, Ruth E and Carrillo, Jos{\'e} A},
	journal = {SIAM Review},
	number = {2},
	pages = {353--372},
	publisher = {SIAM},
	title = {A nonlocal-to-local approach to aggregation-diffusion equations},
	volume = {67},
	year = {2025}}

@article{painter2015nonlocal,
	author = {Painter, Kevin J and Bloomfield, Jennifer M and Sherratt, Jonathan A and Gerisch, Alf},
	journal = {Bulletin of Mathematical Biology},
	number = {6},
	pages = {1132--1165},
	publisher = {Springer},
	title = {A nonlocal model for contact attraction and repulsion in heterogeneous cell populations},
	volume = {77},
	year = {2015}}

@article{painter2024variations,
	author = {Painter, Kevin J and Giunta, Valeria and Potts, Jonathan R and Bernardi, Sara},
	journal = {Journal of the Royal Society Interface},
	number = {219},
	pages = {20240409},
	title = {Variations in non-local interaction range lead to emergent chase-and-run in heterogeneous populations},
	volume = {21},
	year = {2024}}

@article{buttenschon2018space,
	author = {Buttensch{\"o}n, Andreas and Hillen, Thomas and Gerisch, Alf and Painter, Kevin J},
	journal = {Journal of Mathematical Biology},
	number = {1},
	pages = {429--456},
	publisher = {Springer},
	title = {A space-jump derivation for non-local models of cell--cell adhesion and non-local chemotaxis},
	volume = {76},
	year = {2018}}

@article{abercrombie1970contact,
	author = {Abercrombie, M},
	journal = {In vitro},
	number = {2},
	pages = {128--142},
	publisher = {Springer},
	title = {Contact inhibition in tissue culture},
	volume = {6},
	year = {1970}}

@article{steinberg2007differential,
	author = {Steinberg, Malcolm S},
	journal = {Current Opinion in Genetics \& Development},
	number = {4},
	pages = {281--286},
	publisher = {Elsevier},
	title = {Differential adhesion in morphogenesis: a modern view},
	volume = {17},
	year = {2007}}

@article{nakaya2013emt,
	author = {Nakaya, Yukiko and Sheng, Guojun},
	journal = {Cancer Letters},
	number = {1},
	pages = {9--15},
	publisher = {Elsevier},
	title = {{E}{M}{T} in developmental morphogenesis},
	volume = {341},
	year = {2013}}

@article{haensel2018epithelial,
	author = {Haensel, Daniel and Dai, Xing},
	journal = {Developmental Dynamics},
	number = {3},
	pages = {473--480},
	publisher = {Wiley Online Library},
	title = {Epithelial-to-mesenchymal transition in cutaneous wound healing: where we are and where we are heading},
	volume = {247},
	year = {2018}}

@article{mclennan2015vegf,
	author = {McLennan, Rebecca and Schumacher, Linus J and Morrison, Jason A and Teddy, Jessica M and Ridenour, Dennis A and Box, Andrew C and Semerad, Craig L and Li, Hua and McDowell, William and Kay, David and others},
	journal = {Developmental Biology},
	number = {1},
	pages = {12--25},
	publisher = {Elsevier},
	title = {{V}{E}{G}{F} signals induce trailblazer cell identity that drives neural crest migration},
	volume = {407},
	year = {2015}}

@article{brabletz2018emt,
	author = {Brabletz, Thomas and Kalluri, Raghu and Nieto, M Angela and Weinberg, Robert A},
	journal = {Nature Reviews Cancer},
	number = {2},
	pages = {128--134},
	publisher = {Nature Publishing Group UK London},
	title = {{E}{M}{T} in cancer},
	volume = {18},
	year = {2018}}

@article{townes1955directed,
	author = {Townes, Philip L and Holtfreter, Johannes},
	journal = {Journal of Experimental Zoology},
	number = {1},
	pages = {53--120},
	publisher = {Wiley Online Library},
	title = {Directed movements and selective adhesion of embryonic amphibian cells},
	volume = {128},
	year = {1955}}

@article{wang2023open,
	author = {Wang, Hao and Salmaniw, Yurij},
	journal = {Journal of Mathematical Biology},
	number = {5},
	pages = {71},
	publisher = {Springer},
	title = {Open problems in {P}{D}{E} models for knowledge-based animal movement via nonlocal perception and cognitive mapping},
	volume = {86},
	year = {2023}}

@article{bosco2007differential,
	author = {Bosco, Domenico and Rouiller, Dominique G and Halban, Philippe A},
	journal = {Journal of Endocrinology},
	number = {1},
	pages = {21--29},
	publisher = {BioScientifica},
	title = {Differential expression of {E}-cadherin at the surface of rat $\beta$-cells as a marker of functional heterogeneity},
	volume = {194},
	year = {2007}}

@article{roycroft2016molecular,
		title={Molecular basis of contact inhibition of locomotion},
		author={Roycroft, Alice and Mayor, Roberto},
		journal={Cellular and Molecular Life Sciences},
		volume={73},
		number={6},
		pages={1119--1130},
		year={2016},
		publisher={Springer}
	}

@article{jewell2026phenotype,
  title={Phenotype-structured nonlocal aggregation models I: signal production and response},
  author={Jewell, Thomas Jun and Krause, Andrew L and Maini, Philip K and Gaffney, Eamonn A},
  journal={arXiv preprint arXiv:2610.29884},
  year={2026}
}

@article{macfarlane2022individual,
  title={Individual-based and continuum models of phenotypically heterogeneous growing cell populations},
  author={Macfarlane, Fiona R and Ruan, Xinran and Lorenzi, Tommaso},
  journal={AIMS Bioengineering},
  volume={9},
  number={1},
  pages={68--92},
  year={2022}
}

\end{document}